\documentclass[11pt]{amsart}

\usepackage{lmodern}
\usepackage[margin=1.02in]{geometry}
\usepackage{amsmath,amssymb,amsthm,mathtools}
\usepackage{tikz}
\usetikzlibrary{arrows.meta,decorations.markings}
\usepackage{booktabs}
\usepackage{array}
\usepackage{enumitem}
\usepackage[hidelinks]{hyperref}
\usepackage{microtype}
\usepackage{tikz-cd}

\newtheorem{theorem}{Theorem}[section]

\newtheorem{lemma}[theorem]{Lemma}
\newtheorem{corollary}[theorem]{Corollary}
\theoremstyle{definition}
\newtheorem{definition}[theorem]{Definition}
\newtheorem{remark}[theorem]{Remark}

\newcommand{\Z}{\mathbb Z}
\newcommand{\Q}{\mathbb Q}
\newcommand{\R}{\mathbb R}
\newcommand{\C}{\mathbb C}
\newcommand{\CP}{\mathbb{CP}}
\newcommand{\T}{\mathbb T}
\newcommand{\Sp}{\operatorname{Sp}}
\newcommand{\Diff}{\operatorname{Diff}}
\newcommand{\Hom}{\operatorname{Hom}}
\newcommand{\spr}{\operatorname{spr}}
\newcommand{\htop}{h_{\mathrm{top}}}
\newcommand{\hhom}{h_{\mathrm{hom}}}
\newcommand{\tors}{\operatorname{tors}}
\newcommand{\id}{\operatorname{id}}

\title[Minimal entropy Smale fittings]{Smale fittings of minimal entropy in dimension at least six}

\author{Zhijing Wendy Wang}
\address[Wang]{Department of Mathematics, University of Chicago, Chicago, Illinois 60637}
\email{zhijingw@uchicago.edu}

\author{Amie Wilkinson}
\address[Wilkinson]{Department of Mathematics, University of Chicago, Chicago, Illinois 60637}
\email{wilkinso@math.uchicago.edu}

\date{November 30, 2026}

\begin{document}
\begin{abstract} 
Let $M$ be a closed, simply connected smooth manifold of dimension at least $6$, and let $f$ be a diffeomorphism of $M$ with positive homological entropy. We prove that there exists a fitted Smale diffeomorphism $g_k$ smoothly isotopic to $f^k$ that asymtotically realizes the homological entropy: the difference $\htop(g_k)-\hhom(f^k)$ is bounded independently of $k$ and tends to zero along a sequence $k_j\to\infty$.

We also prove that some positive power of $f$ has a fitted Smale representative attaining its homological entropy if and only if the phase $\lambda/|\lambda|$ of every peripheral (largest modulus) eigenvalue $\lambda$ of the homological action $f_*$ is a root of unity. If there is only one peripheral eigenvalue, every sufficiently large iterate has such a minimizer.

We apply these results to smooth projective hypersurfaces, obtaining minimizers in the isotopy classes of explicit products of Picard--Lefschetz monodromies. For suitable random walks on the mapping class groups of these hypersurfaces, the probability that a long product admits such a minimizer tends to one.
\end{abstract}

\maketitle
{\small\tableofcontents}

\section{Introduction}
It is a longstanding question to  find the ``simplest" diffeomorphism in a smooth mapping class. One measure of complexity is topological entropy, the asymptotic growth rate of distinguishable orbits of the system.  A diffeomorphism is simple in this sense if it minimizes topological entropy in its isotopy class.  Another measure of complexity is the
amount of information needed to describe the structure of its orbits.  We call a diffeomorphism $f$ a \emph{Smale diffeomorphism} if it is structurally stable (in particular, Axiom A) and its nonwandering set is $0$-dimensional. The nonwandering (recurrent) obits of a Smale diffeomorphism are completely described by a random walk on a finite graph (that is, by a subshift of finite type; see \cite{Fried1982}).

In this paper, we construct Smale diffeomorphisms that minimize entropy in their isotopy class.
This is one of a trio of papers on entropy minimization by special diffeomorphisms: we obtain here some general results for diffeomorphisms in dimension at least $6$, and our other papers \cite{WangWilkinsonKummer,WangWilkinsonRational} treat the case of $4$-manifolds, for K3 surfaces and blowups of $\CP^2$.

To know  whether a diffeomorphism minimizes topological entropy in its isotopy (or homotopy) class, it is useful to have isotopy (or homotopy)  invariants that supply a lower bound on entropy.  One such lower  is  homological entropy.  For a diffeomorphism $f\colon M\to M$, let
\[
 \rho_{\mathrm{hom}}(f)
:=\max_k\spr\!\left(f_*\colon H_k(M;\R)\longrightarrow H_k(M;\R)\right),
\]
where $\spr(\cdot)$ denotes the spectral radius.
We  define the {\em homological entropy of $f$} by the formula
\[
 \hhom(f):=\log\rho_{\mathrm{hom}}(f).
\]
Shub \cite{Shub} conjectured that for any $C^1$ diffeomorphism of a closed manifold, the topological entropy is bounded below by the homological entropy, i.e.
\[
 \htop(f)\ge \hhom(f).
\]  Yomdin \cite{Yomdin1987} proved this
for smooth ($C^\infty$) diffeomorphisms.\footnote{Shub's conjecture also includes  $C^1$ maps that are not necessarily invertible, and Yomdin proved this as well in the smooth setting. Recently OpenAI has announced a counterexample to the $C^1$ entropy conjecture in the non-invertible case; the diffeomorphism case currently remains open.} Since homological entropy is clearly a homotopy invariant, if $\hhom(f) = \htop(f)$, then $f$ minimizes entropy in its homotopy class.

The mechanism we use to produce Smale diffeomorphisms in this paper is due to Shub and Sullivan \cite{ShubSullivan1975}, following earlier work of Smale and Shub \cite{Smale, Shub}. In this work, they constructed Smale diffeomorphisms that are {\em fitted} to a handle decomposition, whose nonwandering dynamics is described by nonnegative matrices defined  by their action on the handles. In dimensions $6$ and higher, their theorem constructs Smale diffeomorphisms whose entropy is given by their induced chain map.

We use this realization theorem to construct smooth diffeomorphisms attaining, or approaching, this homological lower bound. 
Throughout the paper, eigenvalues are eigenvalues in $\C$, and an eigenvalue $\lambda$ is called \emph{peripheral} if it has largest modulus, i.e. $|\lambda|=\rho_{\mathrm{hom}}(f)$. The \emph{phase} of an eigenvalue is $\lambda/|\lambda|$.

Our first result shows that any positive homological lower bound can be asymptotically attained under iteration.

\begin{theorem}
\label{thm:general-powers}
Let $M^m$, $m\ge6$ be a closed, simply connected smooth manifold, and let $f\colon M\to M$ be a diffeomorphism with $\hhom(f)>0$. 
There is a constant $C\ge0$ such that, for every $n\ge1$, there is a fitted Smale diffeomorphism $g_n$ smoothly isotopic to $f^n$ and satisfying
\[
 0\le\htop(g_n)-\hhom(f^n)\le C,
 \qquad
 \liminf_{n\to\infty}\bigl(\htop(g_n)-\hhom(f^n)\bigr)=0.
\]
\end{theorem}

The asymptotic attainment in Theorem~\ref{thm:general-powers} can be improved to actual attainment under a necessary hypothesis on the peripheral eigenvalues of the homological action.

\begin{theorem}
\label{thm:finite-phase-powers}
Let $M$, $f$ be as in
Theorem~\ref{thm:general-powers}. The following are equivalent.
\begin{enumerate}[label=\textup{(\roman*)}]
\item Some positive power of $f$ is smoothly isotopic to a (fitted) Smale diffeomorphism attaining its homological entropy.
\item For every peripheral eigenvalue  $\lambda$ of $f_\ast$,
%$|\lambda|=e^{\hhom(f)}$, 
the phase $\lambda/|\lambda|$ is a root of unity.
\end{enumerate}
If $M$ is a smooth complex projective hypersurface of complex dimension at least $3$, these conditions are also equivalent to:
\begin{enumerate}[label=\textup{(\roman*)},start=3]
\item Some positive power of $f$ is smoothly isotopic to an Axiom~A diffeomorphism attaining its homological entropy.
\end{enumerate}
Moreover, suppose there exists a $q\ge1$ such that
\[
 (\lambda/|\lambda|)^q=1,
 \quad\text{for every peripheral eigenvalue }\lambda.
\]
Then, for every sufficiently large $n$, the smooth isotopy class of $f^{qn}$ contains a (fitted) Smale diffeomorphism $g_n$ satisfying
\[
 \htop(g_n)=\hhom(f^{qn}).
\]
\end{theorem}

In particular, if there is only one single peripheral eigenvalue for $f$, then every sufficiently large iterate of $f$ has a fitted entropy minimizer.

We next give a quantitative condition under which a given isotopy class contains a minimizer,
without taking a power. The condition measures how strongly the peripheral eigenvalue dominates the remaining homology action. Fix inner products on the real homology groups and equip
$V=\bigoplus_iH_i(M;\R)$ with their orthogonal direct-sum inner product.
For a line $E$ and complementary hyperplane $F$, let $\angle(E,F)$ be their smallest angle.

\begin{theorem}
\label{thm:main}
Let $M^m$, $m\ge6$ be a closed, simply connected smooth manifold, with inner products fixed as above. For every $0<\theta\le\pi/2$ there exists $0<\delta<1$ (depending on $\theta$, $M$ and the chosen inner products) with the following property.
Suppose a diffeomorphism $f\colon M\to M$ has an invariant splitting for $A=f_*|_V$,
\[
 V=E^{uu}\oplus F,\qquad \dim E^{uu}=1,
 \qquad A|_{E^{uu}}=\lambda\cdot\id,
\]
such that
\[\angle(E^{uu},F)\ge\theta, \qquad \|A|_F\|<\delta|\lambda|.
\]
Then $f$ is smoothly isotopic to a fitted Smale
diffeomorphism $g$ with
\[
 \htop(g)=\hhom(f)=\log|\lambda|>0.
\]
\end{theorem}

These constructions also give the following applications on smooth projective hypersurfaces.

\begin{corollary}
\label{cor:hypersurfaces}
Let $X\subset\mathbb{CP}^{\,n+1}$ be a smooth complex hypersurface of degree $D$, where $n, D \ge3$. Then $X$ carries infinitely many fitted Smale diffeomorphisms $g$ in distinct isotopy classes, satisfying
\[
  \htop(g)=\hhom(g)>0.
\]
In particular, each $g$ minimizes topological entropy in its
isotopy class.  These representatives can be chosen as of products of two Picard--Lefschetz monodromies.
\end{corollary}

For these hypersurfaces, we can also describe how frequently attainment occurs among long products of mapping classes.  
Write $\mathcal M^+(X)=\pi_0\Diff^+(X)$ for the group of orientation-preserving smooth mapping classes, and let $V_X$ be the primitive middle real
homology.  
When $n$ is odd, $V_X=H_n(X;\R)$; when $n$ is even, $V_X$ is the orthogonal complement of the class Poincar\'e dual to $h^{n/2}$, where $h$ is the hyperplane class.
Every diffeomorphism preserves $V_X$, since it sends $h$ to $\pm h$.

A linear map is \emph{proximal} if it has a unique eigenvalue of largest modulus, of algebraic multiplicity one.  A semigroup of linear maps is \emph{strongly irreducible} if it does not preserve any finite union of nonzero proper subspaces.

\begin{theorem}
\label{thm:random-hypersurfaces}
Let $X\subset\mathbb{CP}^{\,n+1}$ be a smooth hypersurface of degree $D$, with $n,D\ge3$,
and let $\nu$ be a finitely supported probability measure on
$\mathcal M^+(X)$.  Suppose that the semigroup generated by the action
of $\operatorname{supp}\nu$ on $V_X$ is strongly irreducible and contains
a proximal element.
For independent $\nu$-distributed classes $a_1,a_2,\ldots$, put
$W_\ell=a_\ell\cdots a_1$.
Then with probability tending to one as $\ell\to\infty$, the class $W_\ell$
contains a fitted Smale diffeomorphism $g$ with
\[
  \htop(g)=\hhom(W_\ell)>0.
\]
\end{theorem}

The monodromy groups of smooth hypersurfaces supply measures satisfying these hypotheses, as we explain in Section~\ref{subsec:hypersurfaces}.
In this random-walk sense, most long products have representatives attaining their homological entropy.  The same assertion holds when restricting to positive homological entropy, since that event also has probability tending to one.

Classical examples of smooth entropy minimizers with positive entropy include smooth models of pseudo-Anosov surface maps, obtained by combining the entropy-minimization theorem of Fathi--Shub with the smooth realization theorem of Gerber--Katok \cite{FathiShub1979,GerberKatok1982};
invertible affine maps of tori, nilmanifolds, infra-nilmanifolds, and certain infra-solvmanifolds \cite{MarzantowiczPrzytyckiNil, MarzantowiczPrzytyckiInfraNil,FelshtynLee2015}; 
biholomorphic automorphisms of compact K\"ahler manifolds, by the Gromov--Yomdin theorem \cite{Gromov2003,Yomdin1987}; 
Fried's isentropic Smale fittings of toral automorphisms and his fitted entropy minimizers in every isotopy class on $S^3\times S^3$ \cite{Fried1982,Fried1986}; 
and, more recently, nonholomorphic examples of Farb--Looijenga on K3 surfaces and of Thakar on a Joyce $G_2$-manifold \cite{FarbLooijenga2025,Thakar2026}.

We are not aware of prior constructions of entropy-minimizing diffeomorphisms with positive entropy on smooth complex projective hypersurfaces of complex dimension and degree at least $3$.  
There are no holomorphic examples in this range: the Lefschetz hyperplane theorem implies that $\operatorname{Pic}(X)\cong\mathbb Z$ is generated by the hyperplane class, so every holomorphic automorphism preserves the projective embedding.  
Matsumura--Monsky's finiteness theorem \cite{MatsumuraMonsky1963} then implies that $\operatorname{Aut}(X)$ is finite, and hence every holomorphic automorphism has zero entropy.

\subsection{Proof idea and outline}
\label{subsec:proof-idea}

Section~\ref{sec:SS} states the Shub--Sullivan realization theorem and explains the signed and geometric handle matrices.

In Section~\ref{sec:general-actions}, we put the chain map into block upper triangular form. This separates the homology action from the remaining chain-level information and allows us to prove Theorem~\ref{thm:general-powers}.

In Section~\ref{sec:efficient-construction}, we choose integral generators in a cone
around a dominant eigenvector. Adding one generator and one relation allows the action
on these generators to have entries of a single sign. We then apply the Shub--Sullivan
theorem to prove Theorems~\ref{thm:finite-phase-powers} and~\ref{thm:main}. 

Section~\ref{sec:applications} proves Corollary~\ref{cor:hypersurfaces} and Theorem~\ref{thm:random-hypersurfaces} for hypersurfaces. We also apply the results to Joyce manifolds, products of spheres and their connected sums, complete intersections, and Hilbert schemes of points on K3 surfaces in Appendix~\ref{sec:othapp}.

\section*{Acknowledgment}
We thank Benson Farb for bringing this interesting question to our attention, for suggesting to apply the results to hypersurfaces and many helpful conversations.

\section*{AI Disclosure}
Generative AI was used in the development of this paper.  We view its role in this work as that of a  collaborator, and as with human collaborators, it is difficult and not necessarily desirable to attribute specific  ideas to individual contributors. However, we recognize a need in this transitional period to attempt such an accounting, and here is our best effort at it.

A chatbot assisted with literature searches, helped implement the details of many ideas proposed by the authors, and helped with the composition of part of the paper (primarily Subsection \ref{subsec:lemmaproof} and Appendix \ref{sec:othapp}). Primarily these contributions took place during early summer of 2026. 

The authors take full responsibility for the final content, including both mathematical arguments and historical background.

\section{The Shub--Sullivan theorem and the algebraic reduction}
\label{sec:SS}

\subsection{Shub--Sullivan and efficient chain mappings}

Write $C(M)$ for a finite cellular chain complex of $M$ over $\Z$.
A cellular approximation to $f$ induces a chain map $f_\#\colon C(M)\to C(M)$, well-defined up to chain homotopy.
We call $(C(M),f_\#)$ the \emph{geometric chain mapping of $f$}.

All abstract complexes $C=(C_i,\partial_i)$ below consist of finitely generated free abelian groups in degrees $0,\ldots,m$.
A \emph{based} complex has a chosen ordered integral basis in each degree.  We use $F_i$ for both the degree-$i$ map of a chain mapping
$F\colon C\to C$ and its matrix in these bases; let $|F_i|$ denote the
entrywise absolute-value matrix.

Let $C=(C_i,\partial_i^C)$ and $D=(D_i,\partial_i^D)$ be chain
complexes. Two chain maps $F,F'\colon C\to D$ are \emph{chain homotopic},
written $F\simeq F'$, if there are homomorphisms
$H_i\colon C_i\to D_{i+1}$ satisfying
\[
 F_i-F'_i
 =\partial^D_{i+1}H_i+H_{i-1}\partial^C_i
 \qquad\text{for every }i.
\]
A chain map $u\colon C\to D$ is a \emph{chain equivalence} if there is
a chain map $v\colon D\to C$ such that
\[
 vu\simeq\id_C,\qquad uv\simeq\id_D.
\]

\begin{definition}
\label{def:abstract-chain-mapping}
An \emph{abstract chain mapping for $M$} is a pair $(C,F)$, where
$C$ is a finite based complex chain equivalent to $C(M)$ and
$F\colon C\to C$ is a chain map.
It is \emph{equivalent to the geometric chain mapping of $f$} if
there is a chain equivalence $u\colon C\to C(M)$ such that
\[
 uF\simeq f_\#u.
\]
We also call such a pair an \emph{abstract chain mapping for $f$}.
\end{definition}

\begin{remark}
\label{rem:homology-insufficient}
When homology has torsion, the induced action on homology need not determine the chain-homotopy class. For example, let $a>1$ and consider the chain complex
\[
 C_3=\Z e\oplus\Z v,\qquad C_2=\Z w,
 \qquad \partial e=aw,\quad\partial v=0,
\] with all other groups zero.
The chain map $F_2=1$, $F_3(e)=e+v$, $F_3(v)=v$ induces the identity on $H_2=\Z/a\Z$ and $H_3=\Z$, but is not chain homotopic to the identity.  The coefficient of $v$ in $(\partial H+H\partial)(e)=aH(w)$ is divisible by $a$, whereas its coefficient in $(F-1)(e)$ is one.
\end{remark}

We state the Shub--Sullivan realization theorem in terms of these abstract chain mappings.

\begin{theorem}[Shub--Sullivan {\cite[p.~111]{ShubSullivan1975}}]
\label{thm:SS-input}
Let $f$ be a diffeomorphism of a closed,
simply connected smooth $m$-manifold, $m\ge6$.
Suppose $(C,F)$ is an abstract chain mapping for $f$ and
\begin{equation}\label{equ:homend}
 C_0=C_m=\Z,\qquad C_1=C_{m-1}=0,\qquad
 F_0=1,\quad F_m=\deg f.
\end{equation}
Then $f$ is smoothly isotopic to a smooth fitted
Smale diffeomorphism $g$ satisfying
\[
 \htop(g)=\log\!\left(\max_{0\le i\le m}\spr(|F_i|)\right).
\]
Here the spectral radius of an empty matrix is zero.  The endpoint
maps have unsigned spectral radius one, whether or not $f$ preserves
orientation.
\end{theorem}

\begin{remark}
Shub--Sullivan stated their theorem under the assumption that $(C,F)$ satisfies~\eqref{equ:homend} and $F$ represents the homology class of the graph of $f$; see \cite[p.~111 and \S3, p.~125]{ShubSullivan1975}.
This is implied by our condition in Definition~\ref{def:abstract-chain-mapping} that $F$ is equivalent to $f_\#$. 
To see this, let $v$ be a chain-homotopy inverse of $u\colon C\to C(M)$ and transport the diagonal class to
\[
 \delta=(v\otimes v)_*[\Delta_M]\in H_m(C\otimes C;\Z).
\]
Then $uF\simeq f_\#u$ gives
\[
 (u\otimes u)_*(1\otimes F)_*\delta
   =(1\otimes f_\#)_*[\Delta_M]
   =[\operatorname{Graph}(f)].
\]
For torsion-free integral homology, see also \cite[Theorem~4.7 and Appendix~B]{Franks1982}.
\end{remark}

The following definition describes the chain mappings that give entropy minimizers.

\begin{definition}
\label{def:efficient}
Let $f$ be a diffeomorphism with $\hhom(f)>0$.
An abstract chain mapping $(C,F)$ for $f$ is \emph{efficient} if it satisfies~\eqref{equ:homend} and
\[
 \spr(|F_i|)\le e^{\hhom(f)}\qquad\text{for every }i.
\]
\end{definition}

 We note that the definition allows for several handle layers and several diagonal blocks to have the maximal growth.

\begin{corollary}
\label{prop:efficient}
If $f$ admits an efficient abstract chain mapping, then $f$ is smoothly isotopic to a fitted Smale diffeomorphism $g$ with
\[
 \htop(g)=\hhom(f)>0.
\]
In particular, $g$ minimizes topological entropy among smooth diffeomorphisms inducing the same homology action as $f$.
\end{corollary}

\begin{proof}
Applying the efficient chain mapping to Theorem~\ref{thm:SS-input} gives a fitted Smale diffeomorphism $g$ with $\htop(g)\le\log(\max_i \spr(|F_i|))\le \hhom(f)$.
Since $g$ induces the homology action of $f$, Yomdin's inequality gives $\htop(g)\ge\hhom(f)$.  This proves $ \htop(g)=\hhom(f)$.
\end{proof}

To attain the homological lower bound, it therefore suffices to find an efficient abstract chain mapping.

\subsection{Geometric interpretation}
\label{subsec:geometric-interpretation}

We now explain how the abstract chain mapping determines the handle geometry in Theorem~\ref{thm:SS-input}, and why efficiency gives the desired entropy.

Shub--Sullivan first realize $C$ by a handle decomposition of $M$ whose based cellular chain complex is isomorphic to $C$; see \cite[p.~128]{ShubSullivan1975}.

Write the handle filtration as
\[
 \emptyset=M_{-1}\subset M_0\subset\cdots\subset M_m=M
\]
where the manifold $M_i$ is obtained from $M_{i-1}$ by attaching $i$-handles $h^i_\alpha\cong D^i\times D^{m-i}$ along disjoint embeddings of $S^{i-1}\times D^{m-i}$ into $\partial M_{i-1}$.

The handle basis identifies
\[
 C_i\cong H_i(M_i,M_{i-1};\Z),
\]
and the attaching maps determine the differential.

In each handle, the disks
\[
 c^i_\alpha=D^i\times\{0\},\qquad
 t^i_\alpha=\{0\}\times D^{m-i}
\]
are its \emph{core} and \emph{cocore}; Shub--Sullivan called the cocore a transverse disk.

\medskip
\noindent\textbf{Geometric and algebraic intersections.}
Once the complex is realized as a handle decomposition, Shub--Sullivan isotope $f$ to a diffeomorphism $g$ that preserves the handle filtration:
\[
 g(M_i)\subset\operatorname{int}(M_i).
\]
The next step is to arrange that the number of intersections of each image core with each cocore equals the absolute value of its algebraic intersection number.

Choose orientations of the handles and make the image cores $g(c^i_\alpha)$ transverse to the cocores $t^i_\beta$. By Proposition~2.1 of \cite{ShubSullivan1975}, counting the intersections with and without signs gives
\begin{align*}
 (F_i)_{\alpha\beta}
   &=\sum_{x\in g(c^i_\beta)\cap t^i_\alpha}\epsilon(x),
   \qquad \epsilon(x)\in\{1,-1\},\\
 (G_i)_{\alpha\beta}
   &=\#\bigl(g(c^i_\beta)\cap t^i_\alpha\bigr).
\end{align*}
The signed matrix $F_i$ is the induced map on $H_i(M_i,M_{i-1};\Z)$ in the handle basis. The nonnegative matrix $G_i$ counts geometric intersections, so initially we only have $|F_i|\le G_i$ entrywise.

The absence of $1$- and $(m-1)$-handles and the dimension hypothesis allow oppositely signed pairs of intersections to be cancelled by the Whitney device.  Proposition~2.2 of \cite{ShubSullivan1975} therefore gives a further isotopy after which
\[
 G_i=|F_i|.
\]
This cancellation step requires dimension at least $5$; the realization of the prescribed abstract complex uses dimension at least $6$.

\medskip
\noindent\textbf{Fitting and symbolic dynamics.}
Shub--Sullivan then fit the handle decomposition and the map while preserving the geometric intersection matrices.
Each component of $g(h^i_\beta)\cap h^i_\alpha$ becomes a thinner product handle crossing $h^i_\alpha$ in its core direction.
The map expands along cores and contracts along cocores. The invariant dynamics in each handle layer are consequently coded by a finite directed graph with one vertex for each handle and $(G_i)_{\alpha\beta}$ edges from the $\beta$th handle to the $\alpha$th handle.
Equivalently, using the small product handles as symbols gives a zero-one transition matrix with the same nonzero spectrum as $G_i$; see \cite[Theorem~1.1 and Proposition~1.1]{ShubSullivan1975}.
Its spectral radius determines the entropy in that layer, giving
\[
 \htop(g)=\log\max_i\spr(G_i)
         =\log\max_i\spr(|F_i|).
\]
For an efficient mapping, every recurrent handle block has geometric growth at most $\rho_{\mathrm{hom}}(f)$.  
Triangular off-diagonal terms describe
passage from one block to another without changing the maximal exponential growth.  
Thus the fitted representative attains the homological entropy bound.

\begin{figure}[ht]
\centering
\includegraphics[width=0.9\textwidth]{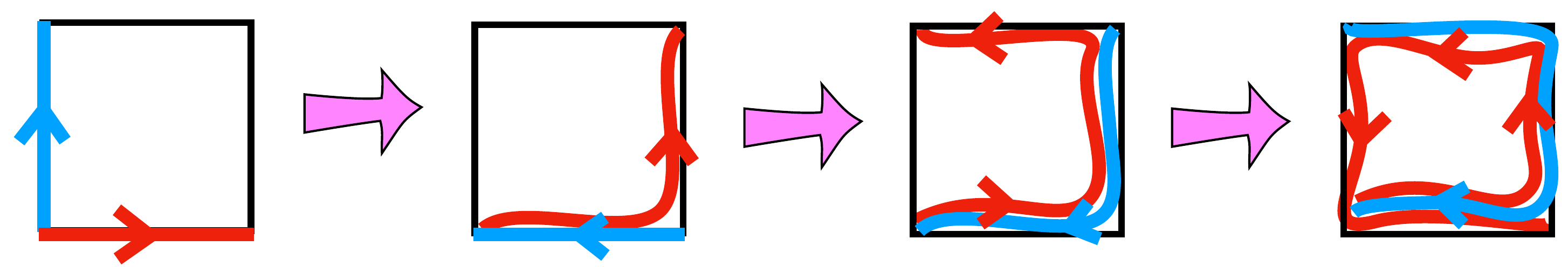}
\caption{The red and blue segments display the images of the cores of the 1-handles under iterates of a fitted map with chain map $F_1$.}
\label{fig:torus-fitting-crossings}
\end{figure}

\medskip
\noindent\textbf{An algebraic example on $\T^2$.}
For the standard cellular complex of $\T^2$ as in Figure~\ref{fig:torus-fitting-crossings} (i), whose differentials vanish, consider the chain map
\[
 F_0=F_2=1,\qquad
 F_1=\begin{pmatrix}1&-1\\1&0\end{pmatrix}.
\]
Here $F_1^3=-I$, whereas
\[
 |F_1|=\begin{pmatrix}1&1\\1&0\end{pmatrix},
 \qquad \spr(|F_1|)=\frac{1+\sqrt5}{2}>1=\spr(F_1).
\]

Here the geometric intersection matrix is the entrywise absolute value of the algebraic intersection
matrix, but its spectral radius is larger. Under iteration, intersections with opposite signs
cancel in the algebraic count, so the geometric count can grow faster;
Figure~\ref{fig:torus-fitting-crossings} illustrates this difference.

A change of integral basis in $C_1=\Z^2$ does not remove this excess.
To see this, note that any integral conjugate $B$ of $F_1$ has the form
\[
 B=\begin{pmatrix}a&b\\c&1-a\end{pmatrix},
 \qquad bc=-(a^2-a+1).
\]
Since $a$ is an integer, $\det|B|=-1$ and $\operatorname{tr}|B|=|a|+|1-a|\ge1$.  Thus
\[
 \spr(|B|)
 =\frac{\operatorname{tr}|B|
       +\sqrt{(\operatorname{tr}|B|)^2+4}}2
 \ge\frac{1+\sqrt5}{2}.
\]

Allowing one additional generator can help remove the excess growth. 
Replace the standard complex by
\[
 \widetilde C_2=\Z^2
 \xrightarrow{\ \widetilde\partial_2\ }
 \widetilde C_1=\Z^3
 \xrightarrow{\ 0\ }\widetilde C_0=\Z,
 \qquad \widetilde\partial_2(r,s)=s\begin{pmatrix}1\\-1\\1\end{pmatrix},
\]
with degree maps
\[
 \widetilde F_2=\operatorname{diag}(1,-1),\qquad
 \widetilde F_1=\begin{pmatrix}0&0&-1\\1&0&0\\0&1&0\end{pmatrix},\qquad \widetilde F_0=1.
\]
 Set
\[
 Y=\begin{pmatrix}1&1&0\\0&1&1\end{pmatrix},\qquad
 z=\begin{pmatrix}1\\-1\\1\end{pmatrix}.\qquad
\]
The maps $(r,s)\mapsto r$, $Y$, and $\id_\Z$ define a chain equivalence to the original complex and intertwine the two chain maps; the kernel of this equivalence is the contractible pair $\Z\xrightarrow{\cong}\Z z$.  

Since $|\tilde F_1|$ is a permutation matrix, every degree map of the new complex has unsigned spectral radius one.  

This illustrates why we allow chain equivalent complexes, rather than only new bases of a fixed complex.

\section{Chain mappings and approximation after powers}
\label{sec:general-actions}

In this section, we prove Theorem~\ref{thm:general-powers} by finding an equivalent chain mapping in block upper triangular form and applying Shub-Sullivan fitting. The same partial results will be used in Section~\ref{sec:efficient-construction} where extra conditions give exact attainment of homological entropy.

Throughout Sections~\ref{sec:general-actions} and~\ref{sec:efficient-construction}, let $M$ be a closed, simply connected smooth manifold of dimension $m\ge6$, and let $f$ be a diffeomorphism with $\hhom(f)>0$. 
Let $L_i=H_i(M;\Z)/\tors H_i(M;\Z)$ be the free summand of the homology. For a free abelian group $L$, we denote by $L[d]$ the chain complex with $L$ in degree $d$ and zero in every other degree.

\subsection{An equivalent chain mapping}
We begin with three algebraic lemmas: two put the chain mapping into block upper triangular form, and the third allows us to replace a block by generators and relations. Their proofs are given in Section~\ref{subsec:lemmaproof}.

First, we use the Smith normal form to give a fixed chain complex $C$ with respect to which every diffeomorphism $f$ of $M$ induces a  block upper triangular chain mapping.
\begin{lemma}
\label{lem:normal-form}
There are a chain complex $C$ chain equivalent to $C(M)$ and a constant $K_M\ge1$, such that every diffeomorphism $f$ admits an abstract chain mapping $(C,F)$  satisfying~\eqref{equ:homend}, whose degree matrices are block upper triangular. 
Its diagonal blocks are the free homology actions $f_*|_{L_i}$ and maps on two-term resolutions of $\tors H_i(M;\Z)$. The unsigned spectral radii of all torsion resolution blocks are at most $K_M$.

If $f_*$ acts trivially on torsion homology, the torsion resolution maps can all be chosen to be identities.
\end{lemma}

We next refine the free homology blocks in Lemma~\ref{lem:normal-form}.

\begin{lemma}\label{lem:rational-refinement}
Let $A$ be an automorphism of $L=\Z^k,k\in \mathbb N$. Then there is an integral basis
of $L$ in which $A$ is block upper triangular and every diagonal block has irreducible characteristic
polynomial over $\Q$. In particular, every diagonal block has distinct eigenvalues and is diagonalizable
over $\C$.
\end{lemma}

The following construction replaces a free diagonal block by a presentation without losing the off-diagonal chain-level information.
For a lattice $L$, denote its dual lattice by $L^*=\Hom(L,\Z)$ and $B^*$ for the dual action of $B\colon L\to L$. 

\begin{lemma}\label{lem:general-block-replacement}
Suppose a block upper triangular abstract chain mapping contains a free complex summand $L[d]$ with diagonal action $B$. Suppose
there is an exact sequence of free abelian groups with the following commutative diagram
\[
\begin{tikzcd}[column sep=large, row sep=large]
0 \arrow[r]
& R \arrow[r,"Z"] \arrow[d,"T"']
& E \arrow[r,"Y"] \arrow[d,"P"']
& L \arrow[r] \arrow[d,"B"]
& 0 \\
0 \arrow[r]
& R \arrow[r,"Z"]
& E \arrow[r,"Y"]
& L\arrow[r]
& 0
\end{tikzcd}
\]
Replacing $L[d]$ by $R\xrightarrow{Z}E$ in degrees $d+1,d$ gives an equivalent abstract chain mapping, which is still block upper triangular with diagonal maps $T,P$ on the new summand, with all other diagonal blocks unchanged.

If we have the same commuting diagram for $B^*\colon L^*\to L^*$ in place of $B\colon L\to L$, then replacing $L[d]$ by $E^*\to R^*$ in degrees $d,d-1$ also gives an equivalent abstract chain mapping with diagonal maps $P^*,T^*$ on the new summand.
\end{lemma}

Geometrically, a split presentation adds cancelling pairs of
adjacent-index handles and changes their integral generators.

\subsection{Approximation after powers}

We are now ready to prove Theorem~\ref{thm:general-powers}.

\begin{proof}[Proof of Theorem~\ref{thm:general-powers}]
Let $\rho=e^{\hhom(f)}>1$. Apply Lemma~\ref{lem:rational-refinement} to the free homology actions of $f$ in degrees $2,\ldots,m-2$, and write $A_\alpha$ for the resulting diagonal blocks. 
For each $f^n$, apply Lemma~\ref{lem:normal-form} using these fixed bases on free homology. We obtain an abstract chain mapping $(C,F_n)$ for $f^n$ whose diagonal blocks are the $A_\alpha^n$ and torsion resolution blocks of unsigned spectral radius at most $K_M$.

Each $A_\alpha$ is diagonalizable over $\C$, so there is $c\ge1$ such that for every $\alpha$
\[
 \spr(|A_\alpha^n|)\le c\spr(A_\alpha)^n\le c\rho^n \qquad \forall n\ge1.
\]
The off-diagonal blocks do not affect spectral radius, so the maximal unsigned radius is at most
\[
  \spr(|F_n|)\le \max\{c\rho^n,K_M,1\}\le\max\{c,K_M,1\}\rho^n.
\]
The Shub--Sullivan theorem (Theorem~\ref{thm:SS-input}) now gives fitted representatives $g_n$ with $h_{top}(g_n)=\log \spr(|F_n|)$, such that $|h_{top}(g_n)-n\cdot \hhom(f)|\le \log(\max\{c,K_M,1\})$. Combined with Yomdin's Theorem, this proves the first inequality.

Next, we further modify the chain complex to get a subsequence where the excess entropy converges to zero. We use the following observation.

\medskip
\noindent\emph{Claim.}
Let $B$ be a real matrix diagonalizable over $\C$ with $r=\spr(B)>0$, and write its peripheral eigenvalues as $re^{\mathrm i\theta_1},\ldots,re^{\mathrm i\theta_s}$.
For every $\varepsilon>0$, there is a nonsingular integral matrix $S$ such that, along every sequence $n_j\to\infty$ satisfying $n_j\theta_k\to0$ modulo $2\pi$ for all $k$, one has
\[
 \spr\bigl(|S^{-1}B^{n_j}S|\bigr)<e^\varepsilon r^{n_j}
\]
for all sufficiently large $j$.

\begin{proof}
    To prove the claim, choose a real change of basis $T$ such that $T^{-1}BT$ is block diagonal with only $1\times1$ and $2\times2$ blocks with peripheral blocks first. Along any such sequence $n_j\theta_k\to0$,
\[
 r^{-n_j}T^{-1}B^{n_j}T\longrightarrow D:=\operatorname{diag}(I,0).
\]
Choose a nonsingular rational matrix $Q$ sufficiently close to $T$ so that
\[
 \|Q^{-1}TDT^{-1}Q\|_1<e^{\varepsilon/2}.
\]
Rescale $Q$ to an integral matrix $S=dQ$. Then for  sufficiently large $j$,
\[
 \spr(|S^{-1}B^{n_j}S|)\le r^{n_j}\cdot r^{-n_j}\|S^{-1}B^{n_j}S\|_1
 \le  r^{n_j}e^{\varepsilon/2}\|Q^{-1}TDT^{-1}Q\|_1<e^{\varepsilon}r^{n_j}.
\]
\end{proof}

Fix $\varepsilon>0$. We modify only the blocks of spectral radius
$\rho=\spr(f_*)$. For such a block in degree at most $m-3$, take
$B_\alpha=A_\alpha$; in degree $m-2$, take $B_\alpha=A_\alpha^*$. Apply the claim to choose an integral matrix $S_\alpha$ for each $B_\alpha$.

Choose an integer $a\ge2$ such that every $aS_\alpha^{-1}$ is integral. Since each $B_\alpha$ is an integral automorphism, there exists a common period $\ell\ge1$ such that
\[
 B_\alpha^\ell\equiv I\pmod a
 \qquad\text{for every }\alpha.
\]
Poincar\'e recurrence on a compact torus gives an increasing sequence $n_j$ of multiples of $\ell$ such that $n_j\theta\to 0$ for any phase $\theta$ of a peripheral eigenvalue. The claim therefore gives, for every $\alpha$ and all sufficiently large $j$,
\[
 \spr\bigl(|S_\alpha^{-1}B_\alpha^{n_j}S_\alpha|\bigr)
 <e^\varepsilon\rho^{n_j}.
\]

Fix such an exponent $n=n_j$. We construct a presentation of each $B_\alpha^n$ as follows. Set
\[
  Y_\alpha=\begin{pmatrix}S_\alpha&I\end{pmatrix},\qquad
 Z_\alpha=\begin{pmatrix}-I\\S_\alpha\end{pmatrix}, \qquad T_\alpha=I,\qquad P_\alpha=\begin{pmatrix}S_\alpha^{-1}B_\alpha^nS_\alpha&S_\alpha^{-1}(B_\alpha^n-I)\\0&I\end{pmatrix}.
\]
Since $B_\alpha^n\equiv I\pmod a$ and $aS_\alpha^{-1}$ is integral, $P_\alpha$ is integral. Let $b$ be the size of $B_\alpha$. A direct calculation shows the sequence
\[
 0\longrightarrow\Z^b\xrightarrow{Z_\alpha}\Z^{2b}
 \xrightarrow{Y_\alpha}\Z^b\longrightarrow0
\]
 is exact, and the displayed maps satisfy the commuting relations. Moreover, 
\[
 \spr(|P_\alpha|)=\max\{\spr(|S_\alpha^{-1}B_\alpha^nS_\alpha|),1\}
 <e^\varepsilon\rho^n.
\]

Insert these resolutions for each $\alpha$ into the chain complex $(C,F_n)$ using
Lemma~\ref{lem:general-block-replacement}, with its dual version in degree $m-2$.
The unchanged free blocks have unsigned spectral radius $o(\rho^n)$, and the torsion blocks
have uniformly bounded unsigned spectral radius. The new blocks satisfy
$\spr(|T_\alpha|)=1$ and $\spr(|P_\alpha|)<e^\varepsilon\rho^n$.
Therefore, applying Shub-Sullivan fitting (Theorem~\ref{thm:SS-input}) gives a fitted representative $g_n$ with $$h_{top}(g_n)\le n\cdot \hhom(f)+\epsilon.$$ Letting $\epsilon\to 0$ proves the second part of Theorem~\ref{thm:general-powers}.
\end{proof}

\subsection{Proof of the lemmas}
\label{subsec:lemmaproof}
\begin{proof}[Proof of Lemma~\ref{lem:normal-form}]
In each degree, put the inclusion of the cellular boundaries into
the cycles in Smith normal (diagonal) form.  In these bases, the chain complex $C(M)$ is a direct sum $C\oplus E$, where $E$ consists of contractible pairs $\Z\xrightarrow{1}\Z$, and $C$ is a direct sum over $i$ of the free part $L_i[i]$ and the torsion part \[
 U_i\xrightarrow{D_i}V_i \qquad\text{in degrees }i+1,i.
\]
Here $U_i$ and $V_i$ are free of the same rank, $D_i$ is diagonal and $V_i/D_iU_i=\tors H_i(M;\Z)$. 
The inclusion $j\colon C\to C(M)$ and projection $p\colon C(M)\to C$ are chain-homotopy inverses, so $\overline F:=pf_\#j$ satisfies $j\overline F\simeq f_\#j$.

To see the block structure, order the summands in degree $i$ as
$C_i=V_i\oplus L_i\oplus U_{i-1}$. The cycles are $V_i\oplus L_i$
and the boundaries are $D_iU_i\subset V_i$. The chain map
$\overline F$ preserves both. It also preserves $V_i$, since a
nonzero multiple of every element of $V_i$ is a boundary and $C_i/V_i$
is torsion-free. Its matrix therefore has the form
\[
 \overline F_i=
 \begin{pmatrix}
 Q_i & * & *\\
 0   & A_i & *\\
 0   & 0   & T_{i-1}
 \end{pmatrix},
 \qquad Q_iD_i=D_iT_i .
\]
On cycles modulo $V_i$, the induced map is the free homology action
$A_i=f_*|_{L_i}$. On $V_i/D_iU_i$, the map induced by $Q_i$ is the
torsion action.

It remains to bound the two blocks $Q_i$ and $T_i$ independently of
$f$ to find the uniform bound $K_M$. For each automorphism of the finite group $V_i/D_iU_i$, fix one
integral lift $\widehat Q_i\colon V_i\to V_i$, choosing the identity
for the identity automorphism. To construct a lift, take each basis
vector $v$ of $V_i$ and choose $\widehat Q_i v$ to represent the
image of its class under the automorphism. The lift preserves $D_iU_i$,
so it determines an integral map $\widehat T_i$ by
$D_i\widehat T_i=\widehat Q_iD_i$.

Take the lift corresponding to the torsion action of $f$. Since
$Q_i$ and $\widehat Q_i$ induce the same map on the quotient, there
is a unique $h_i\colon V_i\to U_i$ with
$D_i h_i=Q_i-\widehat Q_i$. The chain map identities give
\[
 D_i(T_i-\widehat T_i)
   =(Q_i-\widehat Q_i)D_i=D_i h_iD_i,
 \qquad\text{so}\qquad T_i-\widehat T_i=h_iD_i .
\]
Define a degree-one map $h$ on $C$ by $h_i$ on $V_i$ and zero on
the other summands. Then $F=\overline F-\partial h-h\partial$
replaces $Q_i,T_i$ by $\widehat Q_i,\widehat T_i$ in every degree
and preserves all other entries. In particular, $jF\simeq f_\#j$.
There are only finitely many chosen lifts in the finitely many
degrees, so the unsigned spectral radii of their two blocks have
a common bound $K_M\ge1$. For the identity torsion action both
blocks are identities.

Finally, simple connectivity and Poincar\'e duality give
$H_0(M;\Z)=H_m(M;\Z)=\Z$ and $H_1(M;\Z)=H_{m-1}(M;\Z)=0$.
Also $H_{m-2}(M;\Z)\cong H^2(M;\Z)$ is free by the universal
coefficient theorem. Thus no torsion relation group occurs in
degree $m-1$. The decomposition of $C$ now gives $C_1=C_{m-1}=0$
and $C_0=C_m=\Z$, with $F_0=1$ and $F_m=\deg f$ as in
\eqref{equ:homend}.
\end{proof}

\begin{proof}[Proof of Lemma~\ref{lem:rational-refinement}]
We construct the first diagonal block and then proceed by induction
on the rank of $L$. If $L\ne0$, choose a monic irreducible factor $p$
of the characteristic polynomial of $A$ over $\Q$. Since $p$
vanishes at an eigenvalue of $A$, the rational matrix $p(A)$ is
singular. Choose $0\ne w\in L\otimes\Q$ with $p(A)w=0$.
The monic polynomial of least degree annihilating $w$ divides $p$
and has positive degree, so it equals $p$. Writing $s=\deg p$, we
conclude that
\[
 w,Aw,\ldots,A^{s-1}w
\]
form a basis of an $A$-invariant rational subspace $W$ on which
$A$ has characteristic polynomial $p$.

The lattice $K=W\cap L$ spans $W$ and is preserved by both $A$
and $A^{-1}$. Moreover, if a nonzero multiple of $x\in L$ lies
in $K$, then $x\in W$ and hence $x\in K$. Thus $L/K$ is free
abelian. Apply induction to the induced automorphism of $L/K$,
with the rank-zero case empty. An integral basis of $K$ followed
by lifts of the resulting basis of $L/K$ gives the desired basis
of $L$. The first diagonal block has characteristic polynomial $p$,
and the remaining blocks are those obtained on the quotient.
Each block is diagonalizable over $\C$ because its irreducible
characteristic polynomial has distinct roots.
\end{proof}

\begin{proof}[Proof of Lemma~\ref{lem:general-block-replacement}]
Let $K$ be the complex $R\xrightarrow{Z}E$ in degrees $d+1,d$.
Since $L$ is free, choose an integral section $s\colon L\to E$
of $Y$. The splitting $E=Z(R)\oplus s(L)$ writes $K$ as the
direct sum of $s(L)[d]$ and the contractible pair
$R\xrightarrow{Z}Z(R)$. Thus the projection
$\pi\colon K\to L[d]$ given by $Y$ and the inclusion
$j\colon L[d]\to K$ given by $s$ are chain-homotopy inverses,
with $\pi j=\id$.

Write $F$ for the original chain map. Replace $L[d]$ by $K$ and
extend $j$ and $\pi$ by the identity on the complementary complex.
Start with the chain map $jF\pi$. Its diagonal block on $K$ is
$jB\pi$. Replace this block by $(T,P)$, which is a chain map
because $PZ=ZT$. Since $K$ is a direct summand, the resulting map
$F'$ is still a chain map. An original block $u$ mapping into
$L[d]$ from another summand becomes $ju$, and a block $v$ mapping
from $L[d]$ to another summand becomes $v\pi$. Thus $K$ can occupy the old position
of $L[d]$ in the upper triangular order. Finally, $\pi F'=F\pi$.
For $jF\pi$ this follows from $\pi j=\id$, and for the replacement
block it follows from $YP=BY$. Hence $\pi$ gives the required
equivalence.

For the dual assertion, choose a section $s\colon L^*\to E$
of the presentation of $L^*$. Dualizing the split exact sequence
gives
\[
 0\longrightarrow L\xrightarrow{Y^*}E^*
   \xrightarrow{Z^*}R^*\longrightarrow0.
\]
Use $K=(E^*\xrightarrow{Z^*}R^*)$ in degrees $d,d-1$.
Now $j=Y^*$ includes $L[d]$ into $K$, and $\pi=s^*$ projects
back onto $L[d]$. As before, the complementary pair is
contractible. Use $(P^*,T^*)$ on $K$ and form the other blocks
by the same rule. This time the inclusion, extended by the
identity on the other summands, satisfies $F'j=jF$ by
$P^*Y^*=Y^*B$. It gives the chain equivalence in the dual case.
\end{proof} 

\section{Exact attainment}
\label{sec:efficient-construction}

We now modify the chain mapping from Section~\ref{sec:general-actions} so that taking entrywise absolute values does not increase its maximal spectral radius. The resulting mapping is efficient, so Corollary~\ref{prop:efficient} gives an entropy minimizer.

The key step concerns lifting a block with a sufficiently dominant real eigenvalue as in Theorem~\ref{thm:main} to be a positive matrix. We choose integral generators whose positive span is a cone preserved by the action. Adding one generator and one relation allows us to represent this action by a matrix whose entries are all positive (or negative).
Lemma~\ref{lem:general-block-replacement} then inserts this presentation into the chain mapping.

This proves Theorem~\ref{thm:main}; applying the same construction to powers of the irreducible blocks proves Theorem~\ref{thm:finite-phase-powers}.

\subsection{A positive lift}
We begin with a rank $2$-lattice with an action of determinant one, where a change of integral basis makes the action positive.

\begin{lemma}
\label{lem:rank-two-positive}
If $A\in\operatorname{SL}(2,\Z)$ is hyperbolic, then there exists an integral change of basis that conjugates $A$ to $\pm P$ where $P$ has strictly positive integral entries. In particular, $\spr(P)=\spr(A)$.
\end{lemma}

\begin{proof}
Let $\lambda=\spr(A)>1$.  Replacing $A$ by $-A$ if necessary, the eigenvalues of $A$ are $\lambda$ and $\lambda^{-1}$.  Choose corresponding real eigenvectors $v^+,v^-$.

The line $\R v^+$ has irrational slope.
Consecutive continued-fraction convergents to the slope of $v^+$ lie on opposite sides of it and have determinant $\pm1$.
Picking ones sufficiently close to $v^+$ gives an integral basis $b_1,b_2$ such that $A$ maps the cone $\R_+b_1+\R_+b_2$ strictly into its interior. Therefore, the matrix $P$ of $A$ in this basis has strictly positive entries.
\end{proof}

For actions on higher-rank lattice, we now construct a positive lift of the same spectral radius, under the quantitative domination condition in Theorem~\ref{thm:main}.

\begin{lemma}
\label{lem:uniform-lifting}
Let $L$ be a lattice of rank $b\ge2$, with a fixed inner product on $L\otimes\R$, and fix $0<\theta\le\pi/2$.
There exists $0<\delta<1$ with the following property.
Suppose $B\in\operatorname{GL}(L)$ has an invariant splitting $ L\otimes\R=E\oplus F,$ where
\begin{equation}\label{eq:domi}
    \dim E=1,\quad B|_E=\lambda\cdot\id, \quad \|B|_F\|<\delta|\lambda|,\quad \quad\angle(E,F)\ge\theta.
\end{equation}
Then there is an exact sequence with the following commuting diagram
\[
\begin{tikzcd}[column sep=large, row sep=large]
0 \arrow[r]
& \Z \arrow[r,"z"] \arrow[d,"\beta"']
& \Z^{b+1} \arrow[r,"Y"] \arrow[d,"P"']
& L \arrow[r] \arrow[d,"B"]
& 0 \\
0 \arrow[r]
& \Z \arrow[r,"z"]
& \Z^{b+1} \arrow[r,"Y"]
& L \arrow[r]
& 0
\end{tikzcd}
\]
where $P$ and $\beta$ satisfy
\[
 \qquad \spr(|P|)=|\lambda|>\max\{1,|\beta|\}.
\] The entries of $P$ are either all positive or all negative.
\end{lemma}

\begin{proof}
Assume without loss of generality that $\lambda>0$ (otherwise, replace $B,P,\beta$ by $-B,-P,-\beta$).

For each splitting $E\oplus F$, choose a unit vector $v\in E$ and define a cone around the ray $\R_{\ge0}v$ by
\[
 \mathcal C_s(v,F)
 =\{av+w:a\ge0,\ w\in F,\ \|w\|\le sa\}.
\]

\begin{lemma}
\label{lem:domination-cones}
Given $0<\eta<1$ and $R>1$, let
\[
 \delta=
 \min\left\{\eta,\frac12,(4R)^{-b/(b-1)}\right\}.
\]
Then Equation~\ref{eq:domi} implies $\lambda>4R$ and for every $0<s\le1$,
\begin{equation}\label{eq:cone-lifting-conditions}
 B\mathcal C_s(v,F)\subset\mathcal C_{\eta s}(v,F);\qquad
 \|Bx\|\ge R\|x\|,
 \quad\forall x\in\mathcal C_s(v,F).
\end{equation}
\end{lemma}

\begin{proof}
Since $B$ is an integral automorphism,
\[
 1=|\det B|
 =\lambda\,|\det(B|_F)|
 \le\lambda\|B|_F\|^{b-1}
 <\delta^{b-1}\lambda^b.
\]
Thus $\lambda>\delta^{-(b-1)/b}\ge4R$.
For $x=av+w\in\mathcal C_s(v,F)$,
\[
 Bx=\lambda av+Bw,\qquad
 \|Bw\|\le\delta\lambda sa.
\]
This proves the cone inclusion. Moreover,
$\|x\|\le(1+s)a$, so
\[
 \|Bx\|
 \ge\lambda(1-\delta s)a
 \ge\frac{\lambda(1-\delta)}{1+s}\|x\|
 \ge\frac{\lambda}{4}\|x\|
 \ge R\|x\|.
\]
\end{proof}

\begin{lemma}
\label{lem:integral-cone-lift}
Fix $\theta$ and $s$. There are constants $0<\eta<1$ and $R>1$ such that, for any $(v,F)$ with $\angle(v,F)\ge\theta$ and any $B$ satisfying~\eqref{eq:cone-lifting-conditions}, the lattice $L$ has a generating set 
\[
h_1,\ldots,h_{b+1}\in\operatorname{int}\mathcal C_1(v,F)
\]
for which every $Bh_j$ is a strictly positive integral linear combination of these generators.
\end{lemma}

\begin{proof}
Fix $(v,F)$ first. Choose an integral basis $h_1,\ldots,h_b$ in $\operatorname{int}\mathcal C_s(v,F)$ by extending a primitive lattice vector in the cone to a basis and adding sufficiently large positive multiples of that vector to the others.
Choose $\varepsilon>0$ small, and take an integer vector $h_{b+1}$ whose direction is close to $ v-\varepsilon\sum_{i=1}^b h_i.$
Then $h_1,h_2,\cdots, h_{b+1}$ lie in the cone, and $v$ is a strictly positive linear combination of these vectors.

Let $K=\{\sum_{i=1}^{b+1} a_ih_i:a_i>0\}$ be their positive span. Then there exists $\eta>0$ sufficiently small such that $\mathrm{int} \;\mathcal C_{2\eta s}(v,F)\subset K$.

Every sufficiently large lattice vector in $ \;\mathcal C_{\eta s}(v,F)$ is a strictly positive integral combination of the generators $\{h_i\}$.
To see this, write
$ h_{b+1}=\sum_{i=1}^b d_i h_i,\; d_i\in\Z, $
and let
\[
 u=h_{b+1}
   +\sum_{i=1}^b\bigl(1-\min\{0,d_i\}\bigr)h_i.
\]
Then every lattice point in $u+K$ is a strictly positive integral combination of all
the generators. Moreover, since $\mathrm{int}\;\mathcal C_{2\eta s}(v,F)\subset K$, the set
$\mathcal C_{\eta s}(v,F)\setminus(u+K)$ is bounded.  Let
$R>\sup_{x\in \mathcal C_{\eta s}(v,F)\setminus(u+K)}\|x\|/\min_i \|h_i\|$.

Then for any $B$ that satisfies \eqref{eq:cone-lifting-conditions}, each $Bh_j$ lies in $\mathrm{int}\;\mathcal C_{\eta s}(v,F)$,
and
\[
 \|Bh_j\|\ge R\|h_j\|> \sup_{x\in \mathcal C_{\eta s}(v,F)\setminus(u+K)}\|x\|
\] Therefore every $Bh_j$
is a strictly positive integral combination of the $h_i$'s.

We now make these choices uniform over $(v,F)$. Each generating set works for all pairs in a neighborhood of $(v,F)$, and the pairs with $\|v\|=1$ and $\angle(v,F)\ge\theta$ form a compact set. A finite subcover gives finitely many generating sets, so we can choose common constants $\eta$ and $R$.
\end{proof}

Take constants $\eta,R$ from Lemma~\ref{lem:integral-cone-lift} for $s=1$ and choose $\delta$ as in Lemma~\ref{lem:domination-cones}.

We construct $P\colon \Z^{b+1}\to \Z^{b+1}$ and $Y\colon \Z^{b+1}\to L$ by
\[
 Bh_j=\sum_i p_{ij}h_i,\qquad
 P=(p_{ij}),\qquad Ye_i=h_i.
\]
Then $P$ is strictly positive and integral, and $YP=BY$.
Choosing a primitive
generator $z\in \ker Y$ gives a split exact sequence satisfying the commuting diagram
\[0\longrightarrow\Z\xrightarrow{z}\Z^{b+1} \xrightarrow{Y}L\longrightarrow0.
\]
The kernel is $P$-invariant, so $Pz=\beta z$ for an integer $\beta$.

Let $p>0$ be a Perron eigenvector of $P$. Then $Yp$ is a positive linear combination of $\{h_i\}$ which is a non-zero vector in the cone, and $ B(Yp)=YPp=\spr(P)Yp.$
It follows that $\spr(P)$ is an eigenvalue of $B$ with an eigenvector in the cone. It follows from~\eqref{eq:cone-lifting-conditions} that $\spr(P)=\spr(B)=\lambda$.

The Perron eigenvalue is simple and its eigenvector is not in $\ker Y$. This gives $|\beta|<\lambda=\spr(|P|).$
\end{proof}

For a block with a simple real dominant eigenvalue, sufficiently large powers satisfy the required domination condition.
\begin{corollary}
\label{cor:proximal-power-lifts}
Let $B$ be an automorphism of $L\simeq \Z^b$.
Suppose $B$ has a real algebraically simple eigenvalue $\lambda$
with $|\lambda|>1$, and every other eigenvalue has smaller modulus.
Then for every sufficiently large $n$, there is an exact sequence such that the following diagram commutes:
\[
\begin{tikzcd}[column sep=large, row sep=large]
0 \arrow[r]
& \Z \arrow[r,"z"] \arrow[d,"\beta_n"']
& \Z^{b+1} \arrow[r,"Y"] \arrow[d,"P_n"']
& L \arrow[r] \arrow[d,"B^n"]
& 0 \\
0 \arrow[r]
& \Z \arrow[r,"z"]
& \Z^{b+1} \arrow[r,"Y"]
& L \arrow[r]
& 0,
\end{tikzcd}
\]
where $P_n$ and $\beta_n$ satisfy
\[
 \spr(|P_n|)=|\lambda|^n>\max\{1,|\beta_n|\}.
\]
\end{corollary}

\begin{proof}
Fix an inner product, let $E$ be the $\lambda$-eigenspace, and let $F$ be the invariant complement consisting of the other generalized eigenspaces. The angle between $E$ and $F$ is fixed and positive. 

Since $\spr(B|_F)<|\lambda|$, $ \frac{\|B^n|_F\|}{|\lambda|^n}\longrightarrow0,$ so Lemma~\ref{lem:uniform-lifting} applies to every sufficiently large power $B^n$.
\end{proof}

\subsection{Attainment under quantitative domination}

We now give a proof of Theorem~\ref{thm:main}.
\begin{proof}[Proof of Theorem~\ref{thm:main}]
Let
\[
 L_i=H_i(M;\Z)/\tors H_i(M;\Z),
 \qquad A_i=f_*|_{L_i}.
\]
We use the equivalent chain complex $(C,F)$ given by Lemma~\ref{lem:normal-form},
and fix integral bases. Let $K_M$ be the constant supplied by Lemma~\ref{lem:normal-form},
and choose $K\ge K_M$ such that $ \spr(|D|)\le K\|D\|$ for every linear map $D$ on
every $L_i$ (here $K$ depends only on the chosen bases and inner products).

Fix $\theta$, choose a common $\delta_0\in(0,1)$ given by Lemma~\ref{lem:uniform-lifting} for the finitely many lattices $L_i$ of rank at least two $i\in\{2,\ldots,m-2\}$ and their duals. Set
\[
 \delta=\frac12\min\{\delta_0\sin\theta,K^{-1}\}.
\]

Now let $f$ satisfy the hypotheses of Theorem~\ref{thm:main}, and write $A_i=f_*|_{L_i}$ and $A=f_*|_V$. Since $f_*$ has eigenvalue $1$ in $F$, we have
\[
 1\le\|A|_F\|<\delta|\lambda|,
 \qquad |\lambda|>\delta^{-1}>K.
\]
The eigenspace $E^{uu}$ of $\lambda$ lies in some $H_d(M;\R)$, with $2\le d\le m-2$, and every other degree lies in $F$. The lattice $L_d$ has rank at least two, since $|\det A_d|=1$.

If $d\le m-3$, apply Lemma~\ref{lem:uniform-lifting} to $A_d$. If $d=m-2$, apply it to $A_d^*$ instead. We note that the dual splitting has the same angle, and its complementary action has norm at most $ \frac{1}{\sin\theta}\|A|_F\|
 <\delta_0|\lambda|$ so Equation~\ref{eq:domi} is satisfied by $(L_d^*, A_d^*)$.

In either case, Lemma~\ref{lem:uniform-lifting} supplies a
lift $0\to \Z\to \Z^{\dim L_d+1}\to L_d\to 0$. Insert this presentation into $(C,F)$ using Lemma~\ref{lem:general-block-replacement}, with the dual replacement when $d=m-2$. The added diagonal blocks satisfy $\spr(|P|)=|\lambda|$ and $|\beta|<|\lambda|$.

Every other free homology block satisfies
\[
 \spr(|A_i|)\le K\|A_i\| \le K\|A|_F\|<K\delta|\lambda|<|\lambda|.
\]
The torsion blocks have unsigned spectral radius at most $K_M<|\lambda|$ by Lemma~\ref{lem:normal-form}, and the endpoint blocks in degrees $0,m$ have radius one.
The resulting chain mapping is therefore efficient. Corollary~\ref{prop:efficient} gives the required fitted representative $g$ with entropy $\htop(g)=\log|\lambda|>0$.
\end{proof}
\subsection{Proof of Theorem~\ref{thm:finite-phase-powers}}

The part (i) implies (ii) in Theorem~\ref{thm:finite-phase-powers} uses the following general result.
\begin{lemma}
\label{lem:smale-peripheral-phase}
Let $g\colon M\to M$ be a Smale diffeomorphism of a closed manifold.
If $\mu$ is an eigenvalue of $g_*$ on $H_*(M;\C)$ and
$|\mu|=e^{\htop(g)}$, then the phase $\mu/|\mu|$ is a root of unity.
\end{lemma}

\begin{proof}
Choose a filtration $\emptyset=M_0\subset\cdots\subset M_s=M$
adapted to the basic sets $\Lambda_1,\ldots,\Lambda_s$ of $g$.
For each $\Lambda_j$, let $C_j$ be its signed structure matrix and
let $G_j=|C_j|$ be the transition matrix of the corresponding subshift.
Writing $u_j$ for the unstable dimension of $\Lambda_j$, Bowen--Franks
\cite{BowenFranks1977} identify the nonzero spectrum of $g_*$ on
$H_{u_j}(M_j,M_{j-1};\C)$ with that of $C_j$. In every other degree
the relative action is nilpotent.
By the long exact sequence of the pair, the quotient of $H_i(M_j;\C)$
by the image of $H_i(M_{j-1};\C)$ embeds equivariantly in
$H_i(M_j,M_{j-1};\C)$. Induction on $j$ shows that $\mu$ occurs in
some $C_j$. For this $j$,
\[
 |\mu|\le\spr(C_j)\le\spr(G_j)
 =e^{\htop(g|_{\Lambda_j})}\le e^{\htop(g)}=|\mu|.
\]

Write $C_j=C^+-C^-$, where $C^+,C^-$ are its entrywise positive and
negative parts, so that $G_j=C^++C^-$. The nonnegative matrix
\[
 \begin{pmatrix}C^+&C^-\\ C^-&C^+\end{pmatrix}
\]
acts by $G_j$ on the subspace of vectors $(v,v)$ and by $C_j$ on the
complementary subspace of vectors $(v,-v)$. It therefore has spectral
radius $|\mu|$ and eigenvalue $\mu$. By the Perron--Frobenius theorem,
every peripheral eigenvalue of a nonnegative matrix is its spectral
radius times a root of unity.
\end{proof}

We now prove Theorem~\ref{thm:finite-phase-powers}, which allows repeated peripheral eigenvalues and Jordan blocks.

\begin{proof}[Proof of Theorem~\ref{thm:finite-phase-powers}]
Let $\rho=\rho_{\mathrm{hom}}(f)>1$. Suppose \textup{(i)} holds, and
let $g$ be a Smale diffeomorphism isotopic to $f^k$ with
$\htop(g)=\hhom(f^k)$. For every peripheral eigenvalue $\lambda$ of
$f_*$, the eigenvalue $\lambda^k$ of $g_*$ has modulus
$\rho^k=e^{\htop(g)}$. Lemma~\ref{lem:smale-peripheral-phase}
shows that $(\lambda/|\lambda|)^k$ is a root of unity. Hence
$\lambda/|\lambda|$ is a root of unity, proving \textup{(ii)}.

Conversely, assume \textup{(ii)} and fix any common multiple $q$
of the orders of the peripheral phases. Apply
Lemma~\ref{lem:rational-refinement} to the free homology actions of
$f^q$ and denote their irreducible diagonal blocks by $A_\alpha$.
Every block of spectral radius $\rho^q$ has $\rho^q$ as its only
peripheral eigenvalue. This eigenvalue is simple because the
characteristic polynomial of the block is irreducible over $\Q$.
Thus Corollary~\ref{cor:proximal-power-lifts} applies to every such
block for all sufficiently large $n$, using $A_\alpha^*$ in
degree $m-2$.

In these same free homology bases, Lemma~\ref{lem:normal-form} gives
a chain mapping for $f^{qn}$ with free diagonal blocks $A_\alpha^n$
and torsion resolution blocks of unsigned spectral radius at most $K_M$.
Insert the lifts using Lemma~\ref{lem:general-block-replacement},
with the dual replacement in degree $m-2$. Each lifted block has
unsigned spectral radius $\rho^{qn}$ and its relation block has
strictly smaller radius. For every remaining free block,
diagonalizability gives
\[
 \spr(|A_\alpha^n|)\le\|A_\alpha^n\|_1
 =O\bigl(\spr(A_\alpha)^n\bigr)=o(\rho^{qn}).
\]
Since the degree matrices are block upper triangular and $\rho>1$,
the chain mapping is efficient for every sufficiently large $n$.
Corollary~\ref{prop:efficient} then gives a fitted Smale representative
of $f^{qn}$ with entropy $\log(\rho^{qn})=\hhom(f^{qn})$.
This proves \textup{(i)} and the assertion about powers of $f^q$.

If $f_*$ has only one distinct peripheral eigenvalue, it is real
because the homology action is real. Applying the same construction
directly to the irreducible blocks of $f_*$ gives a minimizer for
every sufficiently large iterate, since
Corollary~\ref{cor:proximal-power-lifts} applies to either sign
of the dominant eigenvalue.

For hypersurfaces, \textup{(i)} implies \textup{(iii)} since a Smale
diffeomorphism satisfies Axiom~A. Conversely, suppose $g$ is an Axiom~A
diffeomorphism isotopic to $f^k$ with $\htop(g)=\hhom(f^k)$.
Outside middle degree every nonzero real homology group has rank one,
so $g_*$ acts there by $1$ or $-1$. Thus, for each peripheral
eigenvalue $\lambda$ of $f_*$, the eigenvalue $\lambda^k$ of $g_*$
occurs only in middle degree. Its multiplicities in even and odd
degrees cannot cancel. By \cite[Theorem~5.3]{WangWilkinsonKummer},
its phase $(\lambda/|\lambda|)^k$ is a root of unity. This gives
\textup{(ii)}.
\end{proof}

\subsection{Quadratic homological action}
\label{subsec:quadratic-homology}

In the special case when the characteristic polynomials of the homological actions only has quadratic roots except for $\pm 1$, we get the following minimal entropy attainment result without taking a power.

\begin{corollary}
\label{cor:hypersurface-quadratic}
Let $M$ be a closed, simply connected smooth manifold of dimension at least $6$, and let $f\colon M\to M$ be a diffeomorphism with $\hhom(f)>0$. 

Suppose $f_*$ acts trivially on the torsion subgroups of $H_i(M;\Z)$ for every $i$, and its characteristic polynomial on $\bigoplus_i H_i(M;\Q)$ can be decomposed into products of $x-1$, $x+1$, or $ x^2-a x+1,\; a\in\Z.$
Then the smooth isotopy class of $f$ contains a fitted Smale diffeomorphism $g$ with
\[
 \htop(g)=\hhom(f).
\]
\end{corollary}

\begin{proof}
Lemma~\ref{lem:normal-form} gives an equivalent abstract chain
mapping whose torsion resolution maps are identities.
Apply Lemma~\ref{lem:rational-refinement} to each free homology
block. The rank-one diagonal blocks are $1$ or $-1$.
Each quadratic block with $|a|>2$ is hyperbolic and lies in
$\operatorname{SL}(2,\Z)$. Lemma~\ref{lem:rank-two-positive}
makes it the positive or negative of a strictly positive integral
matrix, so taking absolute values preserves its spectral radius.

The remaining irreducible quadratics have $a=-1,0,1$.
The ring $\Z[x]/(x^2-a x+1)$ is then the Gaussian or Eisenstein
integer ring. The corresponding rank-two lattice is a torsion-free
module of rank one over this Euclidean ring, hence is free.
A generator gives the integral matrix
\[
 \begin{pmatrix}0&-1\\1&a\end{pmatrix},
\]
whose unsigned spectral radius is at most $(1+\sqrt5)/2$.
Positive entropy requires a hyperbolic quadratic factor, so
\[
 \rho_{\mathrm{hom}}(f)\ge\frac{3+\sqrt5}{2}>
 \frac{1+\sqrt5}{2}.
\]
Thus the maximum unsigned spectral radius of the free diagonal
blocks is $\rho_{\mathrm{hom}}(f)$, while the torsion resolution
and endpoint blocks have unsigned spectral radius one.
The degree matrices remain block upper triangular after taking
absolute values, so this chain mapping is efficient.
Corollary~\ref{prop:efficient} gives the required representative.
\end{proof}

\section{Applications to projective hypersurfaces}
\label{sec:applications}

We apply Corollary~\ref{cor:hypersurface-quadratic} to products of two
Picard--Lefschetz monodromies to prove Corollary~\ref{cor:hypersurfaces}.
We then verify the domination condition of Theorem~\ref{thm:main}
for long random products to prove Theorem~\ref{thm:random-hypersurfaces}.

\subsection{Monodromy of projective hypersurfaces}
\label{subsec:hypersurfaces}
Let $n,D\ge3$. A degree-$D$ hypersurface of dimension $n$ is the zero set of a homogeneous polynomial of degree $D$ in $n+2$ variables.
These polynomials form a vector space of dimension $\binom{D+n+1}{n+1}$. Multiplication by a nonzero scalar does not change the zero set, so hypersurfaces are parametrized by its projectivization.

Let $\mathcal U_{n,D}\subset\mathbb{CP}^{\binom{D+n+1}{n+1}-1}$ be the open subset parametrizing smooth (non-singular) hypersurfaces. 

Consider the set of all hypersurfaces as a fiber bundle over $\mathcal U_{n,D}$, with a hypersurface as a fiber:
\[
 \mathcal X_{n,D}
 =\{([p],x):[p]\in\mathcal U_{n,D},\;x\in \mathbb{CP}^{n+1},\; p(x)=0\},
 \qquad \pi([p],x)=[p].
\]
Fix a fiber $X=\{p(x)=0\}$. Transport around a loop based at $[X]=[p]$ gives an orientation-preserving diffeomorphism of $X$, well-defined up to smooth isotopy, called its \emph{monodromy}.

Let $L=H_n(X;\Z)\cap V_X$ be the primitive middle-homology lattice where $V_X=L\otimes\R$ is the primitive middle real homology as in the introduction.
The intersection pairing restricts to a nondegenerate form $\langle\cdot,\cdot\rangle$ on $L$, which is alternating when $n$ is odd and symmetric when $n$ is even.
A loop in $\mathcal U_{n,D}$ around the singular set induces an automorphism of $L$ preserving this form. Denote the resulting representation by
\[
  \mu\colon 
  \pi_1(\mathcal U_{n,D},[X])
  \longrightarrow
  \operatorname{Aut}
  \bigl(L,\langle\cdot,\cdot\rangle\bigr)
\]
and let $\Gamma_{n,D}=\mu(\pi_1(\mathcal U_{n,D},[X]))$ be its image.

Beauville's monodromy theorem shows that $\Gamma_{n,D}$ is a finite-index subgroup of $\operatorname{Aut}\bigl(L,\langle\cdot,\cdot\rangle\bigr)$; see \cite{Beauville1986} and \cite[Theorem~1.1]{CarlsonToledo1999}.  Since $n,D\ge3$,  the real group $G_\R:=\operatorname{Aut}\bigl(V_X,\langle\cdot,\cdot\rangle\bigr)$ has real rank at least two and $\dim V_X\ge10$, see  \cite[Lemma~8.1]{CarlsonToledo1999}.  
Moreover, $\Gamma_{n,D}$ is Zariski dense in $\operatorname{Aut}\bigl(V_X,\langle\cdot,\cdot\rangle\bigr)$; see \cite[Section~1]{CarlsonToledo1999}.

This shows that the action of $\Gamma_{n,D}$ on $V_X$ is strongly irreducible, i.e. it does not preserve any finite union of nonzero proper linear subspaces.
Indeed, the stabilizer of a finite union of nonzero proper linear subspaces is Zariski closed, so any such union preserved by $\Gamma_{n,D}$ is preserved by $G_{\R}$, and the identity component of $G_{\R}$ acts irreducibly in its standard representation. 

\subsection{Products of two Picard--Lefschetz monodromies}
A vanishing cycle of a smooth hypersurface $X$ is an oriented class $\delta\in H_n(X;\Z)$ that represents a $n$-sphere that collapses to a singular point as we apply the transport from $X$ to the discriminant $ \mathbb{CP}^{\binom{D+n+1}{n+1}-1}\setminus \mathcal U_{n,D}$.
Following this path in reverse, going once positively around the discriminant and returning to $X$ gives a loop whose smooth monodromy is the \emph{Picard--Lefschetz monodromy} $\tau_\delta$. We denote its homology class as $T_\delta=(\tau_\delta)_*|H_n(X;\Z)$.
See \cite[Section~1]{CarlsonToledo1999}.

We shall realize minimum entropy in isotopy classes given by a pair of vanishing cycles, then choose infinitely such pairs in distinct isotopy classes to prove Corollary~\ref{cor:hypersurfaces}.

\begin{corollary}
\label{cor:hypersurface-two-cycles}
Let $X\subset\mathbb{CP}^{\,n+1}$ be a smooth hypersurface of degree $D$, where $n,D\ge3$. Let $\alpha,\beta$ be vanishing cycles and let $\tau_\alpha,\tau_\beta$ denote the corresponding smooth Picard--Lefschetz monodromies. Consider the diffeomorphism
\[
 f=\begin{cases}
 \tau_\alpha\tau_\beta^{-1},& n\text{ odd},\\
 \tau_\alpha\tau_\beta,& n\text{ even}.
 \end{cases}
\]
If $s=\langle\alpha,\beta\rangle^2+(-1)^{n+1}\cdot 2> 2$, then $f$ is smoothly isotopic to a fitted Smale diffeomorphism $g$ with
\[
 \htop(g)=\hhom(f)=\log\lambda,\quad
 \lambda=\frac{s+\sqrt{s^2-4}}2>1.
\]
\end{corollary}

\begin{proof}
The Picard--Lefschetz formula describes the action $T_\delta$ on middle homology; see \cite[Equation~(1.4)]{CarlsonToledo1999}.
The hypotheses on $s$ ensure that $\alpha,\beta$ are linearly
independent. 

For odd $n$, we have
\[
 T_\delta(x)=x+\epsilon\langle x,\delta\rangle\delta,
 \qquad \epsilon\in\{1,-1\},
\]
where the sign depends on the convention for the intersection
pairing. On the rational plane spanned by $\alpha,\beta$,
the matrix in the ordered basis $(\alpha,\beta)$ is
\[
 T_\alpha T_\beta^{-1}
 =\begin{pmatrix}1+\langle \alpha,\beta\rangle^2&-\epsilon \langle \alpha,\beta\rangle\\-\epsilon \langle \alpha,\beta\rangle&1\end{pmatrix}.
\]

For even $n$, write
$\langle\alpha,\alpha\rangle=\langle\beta,\beta\rangle=2\epsilon$, then $T_\delta(x)=x-\epsilon\langle x,\delta\rangle\delta$, and on the rational plane spanned by $\alpha,\beta$,
\[
 T_\alpha T_\beta
 =\begin{pmatrix}\langle \alpha,\beta\rangle^2-1&\epsilon \langle \alpha,\beta\rangle\\-\epsilon \langle \alpha,\beta\rangle&-1\end{pmatrix}.
\]
In both cases the determinant is one and the trace is $s>2$.
Both transformations act trivially on the quotient by this rational
plane, so the characteristic polynomial on $H_n(X;\Q)$ is
\[
 (t^2-st+1)(t-1)^{\dim H_n(X;\Q)-2}.
\]

For $k\ne n$, the Lefschetz hyperplane theorem and Poincar\'e
duality give $H^k(X;\Q)=0$ for odd $k$ and $H^k(X;\Q)=\Q h^{k/2}$ for even $k$. Both monodromies fix
$h$, thus $f^*|_{H^k}$, and hence $f_*|_{H^k}$, is the identity except for $k=n$, so $\rho_{\mathrm{hom}}(f)=\lambda$. 

Moreover, $X$ is simply connected, has torsion-free integral homology, and has real dimension $2n\ge6$. Corollary~\ref{cor:hypersurface-quadratic} therefore gives the fitted representative.
\end{proof}

We now prove Corollary~\ref{cor:hypersurfaces}

\begin{proof}[Proof of Corollary~\ref{cor:hypersurfaces}]
Fix a nonzero vanishing cycle $\alpha$. For every
$\gamma\in\Gamma_{n,D}$, the vector $\gamma\alpha$ is again a
vanishing cycle.
We claim that $\{|\langle\alpha,\gamma\alpha\rangle|:\gamma\in \Gamma_{n,D}\}$ is unbounded.

The regular function
\[
 G_{\R}\longrightarrow\R,\qquad
 u\longmapsto\langle\alpha,u\alpha\rangle
\]
has infinite image. In the symplectic case this follows from
transitivity on nonzero vectors. In the indefinite orthogonal
case, a hyperbolic rotation in a plane containing $\alpha$ and
a vector of the opposite norm sign makes the pairing vary.
If the values on $\Gamma_{n,D}$ were bounded, their integrality
would put them in a finite set $E$. Then the polynomial
$ \prod_{e\in E}\bigl(\langle\alpha,u\alpha\rangle-e\bigr) $ would vanish on the Zariski-dense subgroup $\Gamma_{n,D}$ which poses a contradiction.

Taking $\beta=\gamma\alpha$ therefore gives pairs with strictly
increasing trace $s$ satisfying the hypotheses of
Corollary~\ref{cor:hypersurface-two-cycles}.
The resulting spectral radii $\lambda$ are distinct, so the
fitted representatives lie in distinct isotopy classes. These give the infinite family of fitted Smale representatives in distinct isotopy classes.
\end{proof}

\subsection{Random products: proof of Theorem~\ref{thm:random-hypersurfaces}}

Recall that we let $\nu$ be a finitely supported probability measure on $\mathcal M^+(X)=\pi_0 \mathrm{Diff}^+(X)$ whose support generates a strongly irreducible semigroup on $V_X$ containing a proximal element.
For independent $\nu$-distributed classes $a_1,a_2,\ldots$, let $W_\ell=a_\ell\cdots a_1$. We show that the probability that the homology action of $W_\ell$ satisfies the hypotheses of Theorem~\ref{thm:main} tends to one as $\ell\to\infty$.

\begin{proof}[Proof of Theorem~\ref{thm:random-hypersurfaces}]
Let $V=\bigoplus_i H_i(X;\R)$, with inner products making different degrees orthogonal and, when $n$ is even, making the $V_X$ and $h^{n/2}$ orthogonal.
Let $A_\ell$ be the action of $W_\ell$ on $V$ with $s_2(A_\ell)$ the second singular value.

By the theorem of Guivarc'h--Raugi \cite{GuivarchRaugi1985}, strong irreducibility and proximality of the action on $V_X$ give a simple top Lyapunov exponent. Moreover, the actions outside $V_X$ are by $1$ or $-1$.  Since $|\det A_\ell|=1$, the Lyapunov exponents sum to zero, so the top exponent is positive and we have almost surely
\[
 \|A_\ell\|\longrightarrow\infty,\qquad
 \frac{s_2(A_\ell)}{\|A_\ell\|}\longrightarrow0
\]

Fix any $\epsilon>0$. Applying the transversality estimate and
proximality criterion
\cite[Theorem~2.1 and Lemma~2.2]{Aoun2021} to the action on $V_X$,
we obtain $0<\eta<1$ such that, outside an event whose limiting
upper probability is at most $\epsilon$, $A_\ell$ has a simple
real dominant eigenvalue $\lambda_\ell$ with
\[
 |\lambda_\ell|\ge\eta\|A_\ell\|>1.
\]
Let $E_\ell$ be its eigenline and $F_\ell$ the invariant
complementary hyperplane.

We check the domination required by Theorem~\ref{thm:main}.
If $v$ is a unit normal to $F_\ell$, then
$A_\ell v-\lambda_\ell v\in F_\ell$. Thus, for $x\in F_\ell$,
\[
 |\lambda_\ell|\,\|A_\ell x\|
 \le \|A_\ell v\wedge A_\ell x\|
 \le \|\wedge^2 A_\ell\|\,\|x\|.
\]
Since $\|\wedge^2 A_\ell\|=\|A_\ell\|s_2(A_\ell)$, this gives
\[
 \frac{\|A_\ell|_{F_\ell}\|}{|\lambda_\ell|}
 \le \frac{s_2(A_\ell)}{\eta^2\|A_\ell\|}.
\]
Projecting a unit vector of $E_\ell$ orthogonally onto $F_\ell$
also gives
\[
 |\lambda_\ell|
 \le \|A_\ell\|\sin\angle(E_\ell,F_\ell)
      +\|A_\ell|_{F_\ell}\|,
\]
and therefore
\[
 \sin\angle(E_\ell,F_\ell)
 \ge \eta-\frac{s_2(A_\ell)}{\eta\|A_\ell\|}.
\]

Fix $\theta=\arcsin(\eta/2)$ and let $\delta$ be the corresponding constant
in Theorem~\ref{thm:main}. Since $s_2(A_\ell)/\|A_\ell\|\to0$ in
probability, the event
\[
 \frac{s_2(A_\ell)}{\|A_\ell\|}<\eta^2\min\{\delta,1/2\}
\]
has probability tending to one. On its intersection with the event
$|\lambda_\ell|\ge\eta\|A_\ell\|>1$ above, the two estimates give
$\angle(E_\ell,F_\ell)\ge\theta$ and
$\|A_\ell|_{F_\ell}\|<\delta|\lambda_\ell|$.
Theorem~\ref{thm:main} therefore gives a fitted entropy minimizer in
$W_\ell$ on this intersection. Its probability is at least
$1-\epsilon$ for $\ell$ sufficiently large. Letting $\epsilon\to0$ proves the theorem.
\end{proof}

The finite supported measures satisfying the hypotheses can be supplied by the monodromy group.
Choose finitely many loops whose images generate $\Gamma_{n,D}$, include their inverses, and assign positive probability to their smooth monodromy classes. Such a finite generating set exists because $\mathcal U_{n,D}$ is smooth and quasiprojective.
The induced semigroup is $\Gamma_{n,D}$, whose action is strongly irreducible and contains a proximal element by the two-cycle construction above.

\appendix
\section{Other applications}\label{sec:othapp}

We now apply our results to several families of simply connected manifolds.

\subsection{Thakar's diffeomorphisms on a Joyce
\texorpdfstring{$G_2$}{G2}-manifold}
\label{sec:Joyce examples}

Our first application concerns Thakar's entropy-minimizing diffeomorphisms on a particular $7$-manifold constructed by Joyce.

A \emph{$G_2$-manifold} is a Riemannian $7$-manifold whose holonomy
group is contained in $G_2$.  Here holonomy is the group of linear maps
obtained by parallel transport around loops, and $G_2\subset
\operatorname{SO}(7)$ is the stabilizer of the $3$-form
\[
 \varphi_0:=e^{123}+e^{145}+e^{167}+e^{246}
             -e^{257}-e^{347}-e^{356},
 \qquad
 e^{ijk}:=dx_i\wedge dx_j\wedge dx_k.
\]
Joyce constructed compact examples of $G_2$-manifold by resolving singularities of finite quotients of a torus.  We use his Example~7 \cite{Joyce1996II}, as described in \cite[Section~2]{Thakar2026}.

Let $\xi:=e^{2\pi i/3}$ and
\[
 \Lambda:=\Z^3+\xi\Z^3\subset\C^3,
 \qquad
 \mathbb A:=(\C^3\times\R)/(\Lambda\times\Z).
\]
The maps
\[
 \alpha(z,x):=(\xi z,x+1/3),\qquad
 \beta(z,x):=(-\overline z,-x)
\]
generate a group $\Gamma$ isomorphic to the symmetric group $S_3$,
acting on this $7$-torus.
The quotient $\mathbb A/\Gamma$ has two singular $3$-tori, each
with a neighborhood modeled on $\T^3\times(B^4/\{\pm1\})$.
Replace each such neighborhood by $\T^3\times E$, where
$E$ is the disk bundle over $S^2$ of Euler number $-2$.
Their boundaries agree, since
$\partial E\cong S^3/\{\pm1\}$.
The resulting smooth manifold $M$ is closed and simply connected;
Joyce proves that it admits a metric with holonomy $G_2$.
The zero section of each copy of $E$ is the \emph{exceptional sphere}
introduced by the resolution.

For $T\in\operatorname{SL}(3,\Z)$, the toral map
\[
 (z,x)\longmapsto(Tz,x)
\]
commutes with $\Gamma$.  Thakar modifies its action in the normal
directions near the singular tori so that it extends to a
diffeomorphism $f_T\colon M\to M$; near each exceptional sphere the
extension acts by $T$ on the base $\T^3$ and by the identity in the
resolved normal direction \cite[Section~2.1]{Thakar2026}.
These base and normal actions determine the additional homology
eigenvalues contributed by the resolution.

\begin{corollary}
Suppose that $T\in\operatorname{SL}(3,\Z)$ is hyperbolic and has
exactly one expanding eigenvalue $\lambda$, counted with algebraic
multiplicity.  For every sufficiently large integer $q$, the smooth
isotopy class of $f_T^q$ contains a fitted Smale diffeomorphism $g_q$ with
\[
 \htop(g_q)=\hhom(f_T^q)=2q\log|\lambda|.
\]
\end{corollary}

Thakar's representative $f_T$ already attains homological entropy
under these hypotheses \cite[Theorem~3.3]{Thakar2026}.
The corollary gives representatives of its iterates with the same
entropy and a $0$-dimensional nonwandering set.

\begin{proof}
We show that $\lambda^2$ is the unique eigenvalue of largest modulus
on total homology.  Write $\lambda_1:=\lambda,\lambda_2,\lambda_3$
for the eigenvalues of $T$, counted with algebraic multiplicity,
and put $a:=|\lambda|>1$.  Since $T$ is real and has just one
expanding eigenvalue, $\lambda$ is real and algebraically simple.
The identity $\det T=1$ gives
\[
 a^{-1}<|\lambda_2|,|\lambda_3|<1.
\]

First consider the classes inherited from $\mathbb A/\Gamma$.
They correspond to the $\Gamma$-invariant cohomology of $\mathbb A$.
In degree $2$ this is spanned by
\[
 \operatorname{Re}(dz_i\wedge d\overline z_j),
 \qquad 1\le i<j\le3,
\]
and in degree $3$ by
\[
 \operatorname{Im}(dz_1\wedge dz_2\wedge dz_3),\qquad
 \operatorname{Im}(dz_i\wedge d\overline z_j)\wedge dx,
 \qquad 1\le i\le j\le3;
\]
see \cite[Section~3.1]{Thakar2026}.
The actions on these spaces are the exterior square of $T^*$
in degree $2$, and the direct sum of the identity and the symmetric
square of $T^*$ in degree $3$.  Their eigenvalues are therefore
$\lambda_i\lambda_j$ with $i<j$, and $1$ together with
$\lambda_i\lambda_j$ with $i\le j$, respectively.

Next consider the two resolutions.  The additional contribution
to $H^r(M;\C)$ from each resolution is
\[
 H^{r-2}(\T^3;\C)\otimes H^2(S^2;\C).
\]
The second factor comes from the exceptional sphere and is fixed,
while the action on the first factor is $T^*$.
Thus each resolution adds an eigenvalue $1$ in degree $2$ and
the eigenvalues $\lambda_1,\lambda_2,\lambda_3$ in degree $3$.
Combining these contributions, the eigenvalues, with multiplicity, are
\begin{align*}
 H^2(M;\C):&\quad
   \{\lambda_i\lambda_j:1\le i<j\le3\}\ \text{and two copies of }1,\\
 H^3(M;\C):&\quad
   \{\lambda_i\lambda_j:1\le i\le j\le3\},\quad 1,\quad
   \text{and two copies of each }\lambda_i.
\end{align*}

The map $f_T$ preserves orientation, so Poincar\'e duality gives
the reciprocal eigenvalues in degrees $5$ and $4$.
Also $H^1(M;\C)=H^6(M;\C)=0$, and the actions in degrees $0$
and $7$ are the identity.  We have thus accounted for all degrees.

The eigenvalue $\lambda^2=a^2$ occurs once, in $H^3(M;\C)$.
Every other eigenvalue in degrees $2$ and $3$ has modulus less
than $a^2$.  Since $|\lambda_i|>a^{-1}$ for every $i$, the
reciprocal products also have modulus less than $a^2$; the
reciprocals of the individual $\lambda_i$ have modulus less than $a$.
It follows that $a^2$ is the unique algebraically simple eigenvalue
of largest modulus on total cohomology.  The Kronecker pairing gives
the same eigenvalues on homology.
Its phase is $1$, so Theorem~\ref{thm:finite-phase-powers} applies
to every sufficiently large iterate.
\end{proof}

\subsection{The manifold \texorpdfstring{$S^3\times S^3$}{S3 x S3}}

Fried proved that every smooth isotopy class on $S^3\times S^3$
contains a fitted representative attaining its homological entropy
\cite[Theorem~3, p.~859]{Fried1986}.
His proof constructs word maps and deforms them to fitted maps
without changing their entropy.  Our methods give the following
positive-entropy case directly.

\begin{corollary}[Fried]
\label{cor:spheres-unpowered}
Let $f$ be an orientation-preserving diffeomorphism of
$S^3\times S^3$ whose action $A$ on $H_3(S^3\times S^3;\Z)$ is
hyperbolic.  The smooth isotopy class of $f$ contains a fitted Smale
diffeomorphism $g$ with
\[
 \htop(g)=\hhom(f)=\log\spr(A).
\]
In particular, $g$ minimizes entropy in this isotopy class.
\end{corollary}

\begin{proof}
The intersection pairing on $H_3(S^3\times S^3;\Z)\cong\Z^2$
is alternating.  Since $f$ preserves orientation,
$A\in\operatorname{SL}(2,\Z)$.
Lemma~\ref{lem:rank-two-positive} gives an integral basis in which
$A=\sigma P$, where $\sigma\in\{1,-1\}$ and every entry of $P$
is positive.  In this basis $|A|=P$, so
$\spr(|A|)=\spr(A)$.

We use an observation that will also apply to the next two families.
When integral homology is torsion-free, Smith normal form splits
the cellular chain complex into its graded homology, with zero
differential, and contractible pairs.  Projection onto homology
and inclusion back into the cellular complex give a chain-homotopy
equivalence.  Transporting $f_\#$ by these maps gives the induced
homology action, so the graded homology with this action is an
abstract chain mapping for $f$.

Here the only nonzero groups and maps are
\[
 C_0=C_6=\Z,\qquad C_3=\Z^2,\qquad
 F_0=F_6=1,\qquad F_3=\sigma P.
\]
They satisfy the endpoint conditions \eqref{equ:homend}, and
$\spr(|F_3|)=e^{\hhom(f)}$.  This chain mapping is efficient;
Corollary~\ref{prop:efficient} gives the required representative
in the isotopy class of $f$.
\end{proof}

\subsection{Connected sums of products of odd-dimensional spheres}

For $g\ge1$ and odd $n\ge3$, let
\[
 W_g^{2n}:=\#^g(S^n\times S^n)
\]
be the connected sum of $g$ copies of $S^n\times S^n$.
It is simply connected, and its homology is free abelian and
concentrated in degrees $0,n,2n$.  The middle group
$H_n(W_g^{2n};\Z)\cong\Z^{2g}$ has a unimodular alternating
intersection pairing.  After choosing a symplectic basis, the
automorphisms preserving this pairing form $\Sp_{2g}(\Z)$.

The image of the homology action
\[
 \pi_0\Diff^+(W_g^{2n})\longrightarrow\Sp_{2g}(\Z)
\]
is a subgroup $G_g$ of finite index
\cite[Introduction, Equation~(1), and Section~1.2]{Krannich2020}.
This gives enough smoothly realizable actions to construct
infinitely many entropy minimizers.

\begin{corollary}
For every $g\ge1$ and every odd $n\ge3$, the manifold
$W_g^{2n}$ has infinitely many smooth isotopy classes containing
fitted Smale diffeomorphisms that attain positive homological entropy.
\end{corollary}

\begin{proof}
Choose a symplectic basis and let $Q$ act by
\[
 H:=\begin{pmatrix}2&1\\1&1\end{pmatrix},
 \qquad \lambda:=\spr(H)=\frac{3+\sqrt5}{2},
\]
on the first symplectic pair and by the identity on the other pairs.
Since $G_g$ has finite index, $Q^b\in G_g$ for some $b\ge1$.
Choose a diffeomorphism $f$ inducing $Q^b$.
For each $\ell\ge1$, the middle homology action of $f^\ell$ is
\[
 H^{b\ell}\oplus I_{2g-2},
\]
a nonnegative matrix of spectral radius $\lambda^{b\ell}$.
The actions in degrees $0$ and $2n$ are the identity.

The graded homology therefore gives an efficient abstract chain
mapping, just as in the proof of
Corollary~\ref{cor:spheres-unpowered}.
Corollary~\ref{prop:efficient} gives a fitted Smale representative
of $f^\ell$ with entropy $b\ell\log\lambda$.
These spectral radii are distinct, so the isotopy classes are distinct.
The integer $b$ is needed to realize the homology action smoothly;
each resulting class already admits the required fitted representative.
\end{proof}

\subsubsection*{Several eigenvalues of largest modulus}
On $W_q^6=\#^q(S^3\times S^3)$, every symplectic automorphism
of middle homology is smoothly realizable
\cite[diagram~(1) and Section~1.1]{Crowley2011}.
We can consequently arrange for $q$ peripheral eigenvalues and
still attain homological entropy in the original isotopy class.

Using the matrix $H$ and number $\lambda$ just defined, identify
middle homology with $(\Z^2)^q$ and set
\[
 A_q(x_1,\ldots,x_q):=(Hx_q,x_1,\ldots,x_{q-1}).
\]
The direct sum of the standard alternating forms is preserved by
$A_q$, and
\[
 A_q\ge0,\qquad
 A_q^q=\operatorname{diag}(H,\ldots,H),\qquad
 \det(tI-A_q)=t^{2q}-3t^q+1.
\]
Choose a diffeomorphism $f_q$ inducing $A_q$.
Its graded homology, with maps $1,A_q,1$ in degrees $0,3,6$,
is efficient.  Corollary~\ref{prop:efficient} gives a fitted Smale
diffeomorphism $g_q$ smoothly isotopic to $f_q$ such that
\[
 \htop(g_q)=\hhom(f_q)=\frac{\log\lambda}{q}.
\]
The peripheral eigenvalues are
$\lambda^{1/q}\exp(2\pi i k/q)$, $0\le k<q$.
In the fitted construction, the middle handles occur in $q$ pairs:
the pairs cycle, and the block $H$ appears on returning to the
first pair.  One circuit takes $q$ iterates, which explains the
factor $1/q$.  The displayed entropy is that of $g_q$ itself;
these examples lie on different manifolds as $q$ varies.

\subsubsection*{An irrational peripheral phase}
We next give a diffeomorphism of $W_2^6$ for which no positive
iterate has a fitted representative attaining homological entropy.
Consider the matrices
\[
 A:=\begin{pmatrix}
 0&0&0&-1\\1&0&0&-1\\0&1&0&-3\\0&0&1&-1
 \end{pmatrix},\qquad
 J:=\begin{pmatrix}
 0&0&1&-1\\0&0&0&1\\-1&0&0&0\\1&-1&0&0
 \end{pmatrix}.
\]
They satisfy $A^TJA=J$ and $\det J=1$.
The unimodular alternating form $J$ is integrally equivalent to
the middle intersection form of $W_2^6$.
Thus the same realization result gives a diffeomorphism $f$
whose middle homology action, in this basis, is $A$.

Its characteristic polynomial is
\[
 p(t):=t^4+t^3+3t^2+t+1.
\]
The equation $p(t)/t^2=0$ becomes $z^2+z+1=0$ after setting
$z:=t+t^{-1}$.  It follows that $p$ has no real root and no root
of modulus one: either would make $z$ real.
Its roots can therefore be written
$\alpha,\overline\alpha,\alpha^{-1},\overline\alpha^{-1}$,
where $\rho:=|\alpha|>1$.
To determine their phases, put
\[
 u:=\rho^2+\rho^{-2}>2,\qquad
 v:=\alpha/\overline\alpha+\overline\alpha/\alpha\in[-2,2].
\]
The elementary symmetric functions of the roots give
$u+v=1$ and $uv=-5$, so
\[
 v=\frac{1-\sqrt{21}}2.
\]
The other algebraic conjugate of $v$ exceeds $2$.
If $\alpha/\overline\alpha$ were a root of unity, all conjugates
of its sum with its inverse would belong to $[-2,2]$.
It follows that $\alpha/\overline\alpha$ is not a root of unity;
neither is $\alpha/\rho$, whose square is
$\alpha/\overline\alpha$.

Theorem~\ref{thm:finite-phase-powers} now rules out a fitted
entropy minimizer for every positive iterate of $f$.
Theorem~\ref{thm:general-powers} nevertheless gives fitted
representatives of a sequence of iterates whose entropies exceed
their homological lower bounds by amounts tending to zero.

\subsection{\texorpdfstring{$6$}{6}-dimensional complete intersections}

A smooth complex complete intersection of complex dimension $3$
is the common zero set of $r$ homogeneous polynomials in
$\mathbb{CP}^{r+3}$, with independent differentials along their
common zero set.  Its underlying smooth manifold has real
dimension $6$.  Kreck and Su study a larger class of manifolds
that includes these examples: closed, oriented, simply connected
$6$-manifolds $M$ such that
\[
 H_2(M;\Z)\cong\Z,\qquad x^3\ne0,
 \quad\text{where }x\text{ generates }H^2(M;\Z).
\]
These are the hypotheses in
\cite[Definition~2.2]{KreckSu2025}.

For such an $M$, integral homology is torsion-free,
$H_1=H_5=0$, and $H_2\cong H_4\cong\Z$.
The middle intersection pairing is unimodular and alternating,
so $b_3(M)=2g$ for some $g\ge0$.
Kreck--Su's realization theorem says that every symplectic
automorphism of $H_3(M;\Z)$ is induced by an orientation-preserving
diffeomorphism \cite[Theorem~2.3]{KreckSu2025}.
As with the sphere products, we can use nonnegative symplectic
matrices to obtain efficient chain mappings.

\begin{corollary}
Let $M$ be a closed, oriented, simply connected $6$-manifold with
$H_2(M;\Z)\cong\Z$ and $x^3\ne0$ for a generator
$x\in H^2(M;\Z)$.  If $b_3(M)>0$, then $M$ has infinitely many
smooth isotopy classes containing fitted Smale diffeomorphisms
that attain positive homological entropy.
\end{corollary}

\begin{proof}
Choose a symplectic basis of $H_3(M;\Z)$.
For each $\ell\ge1$, the realization theorem gives an
orientation-preserving diffeomorphism $f_\ell$ whose middle
homology matrix is $H^\ell\oplus I_{2g-2}$, with $H$ as above.
We first check its action in the other degrees.

On $H^2(M;\Z)$, the map $f_\ell^*$ sends $x$ to either $x$ or $-x$.
Since $f_\ell$ preserves orientation and $x^3\ne0$,
\[
 \langle (f_\ell^*x)^3,[M]\rangle
   =\langle x^3,[M]\rangle
\]
implies $f_\ell^*x=x$.
The nonzero class $x^2$ is then fixed as well.
Because $H^4(M;\Z)\cong\Z$, this implies that the action on
$H^4(M;\Z)$ is the identity, even if $x^2$ is not a generator.
The corresponding homology actions are also the identity.

All degree matrices on graded homology are now nonnegative,
and their largest spectral radius is $\lambda^\ell$, where
$\lambda=(3+\sqrt5)/2$.
This gives an efficient abstract chain mapping, so
Corollary~\ref{prop:efficient} supplies a fitted Smale representative
of $f_\ell$ with entropy $\ell\log\lambda$.
The distinct spectral radii imply that these isotopy classes are distinct.
\end{proof}

For example, a smooth quintic hypersurface in $\mathbb{CP}^4$
has $b_3=204$ \cite[Section~2.2]{KreckSu2025}, so the corollary
applies to its underlying $6$-manifold.

\subsection{Hilbert schemes of points on K3 surfaces}
\label{sec:Hilbert examples}

We next start with a positive-entropy automorphism of a projective
K3 surface and obtain examples in every real dimension $4n$,
$n\ge2$.
For a smooth projective surface $S$, the \emph{Hilbert scheme
of $n$ points} $S^{[n]}$ parametrizes zero-dimensional subschemes
$Z\subset S$ of length $n$, meaning
$\dim_\C H^0(Z,\mathcal O_Z)=n$.
Over configurations of distinct points this is just the space of
unordered $n$-tuples.  The Hilbert--Chow map
\[
 S^{[n]}\longrightarrow S^n/S_n
\]
sends a subscheme to its support with multiplicities; it resolves
the singularities where points coincide.
When $S$ is a K3 surface, $S^{[n]}$ is a smooth, simply connected
projective manifold of complex dimension $2n$
\cite[Proposition~6 and Theorem~3, p.~768]{Beauville1983}.

Let $\phi\colon S\to S$ be any positive-entropy automorphism of a projective
K3 surface. Then its action on $H^2(S;\C)$ necessarily has a simple eigenvalue $\lambda>1$ which is a Salem number,
and every other eigenvalue has modulus at most one
\cite[\S6, Eq.~(6.1)]{McMullen2016}.
The induced automorphism is
\[
 \phi^{[n]}\colon S^{[n]}\longrightarrow S^{[n]},
 \qquad Z\longmapsto\phi(Z).
\]
We will show that $\lambda^n$ is its unique eigenvalue of largest
modulus on total homology, which gives the following consequence.

\begin{corollary}
For every $n\ge2$ and every sufficiently large integer $k$,
the smooth isotopy class of $(\phi^{[n]})^k$ contains a fitted
Smale diffeomorphism of entropy $kn\log\lambda$.
\end{corollary}

\begin{proof}
Nakajima describes the cohomology of the Hilbert schemes in terms
of that of $S$ \cite[Theorems~3.1 and~3.5]{Nakajima1997}.
The description is equivariant: the incidence correspondences
in his construction are preserved by automorphisms of $S$.
For a K3 surface it gives an isomorphism of graded vector spaces
with their induced automorphisms
\begin{equation}
 \bigoplus_{n\ge0}H^*(S^{[n]};\C)q^n
 \cong
 \operatorname{Sym}\!\left(
   \bigoplus_{j\ge1}H^*(S;\C)[2(j-1)]q^j
 \right).
 \label{eq:Fock-graded}
\end{equation}
Here $\operatorname{Sym}$ denotes the symmetric algebra;
the cohomology of $S$ is concentrated in even degrees.
The exponent of the formal variable $q$ is called the
\emph{weight}; on the left it is the number of points.
On the right, a class in $H^a(S;\C)$ in the $j$th summand
gives a generator of weight $j$ and degree $a+2(j-1)$.
The automorphism acts on this generator by the action of $\phi^*$
on the original class.

In a product of these generators, weights and degrees add and
eigenvalues multiply.  Since $\lambda$ is the only eigenvalue
of modulus greater than one on $H^*(S;\C)$, a product of total
weight $n$ has eigenvalue of modulus at most $\lambda^n$.
Equality requires $n$ factors, each of weight $1$ and each
carrying the eigenvalue $\lambda$.  The $\lambda$-eigenspace
of $H^2(S;\C)$ is one-dimensional, so there is exactly one
such monomial.  Equivalently, triangularizing $\phi^*$ and
using the induced monomial bases in \eqref{eq:Fock-graded}
shows that $\lambda^n$ has algebraic multiplicity one.
It lies in degree $2n$.

The Kronecker pairing identifies the cohomology action with the
transpose of the homology action, so $\lambda^n$ is also the
unique eigenvalue of largest modulus on total homology.
The manifold $S^{[n]}$ is simply connected and has real dimension
$4n\ge8$.  Since the phase of $\lambda^n$ is $1$,
Theorem~\ref{thm:finite-phase-powers} gives the conclusion.
\end{proof}

The original holomorphic automorphism has entropy $n\log\lambda$
by the Gromov--Yomdin theorem \cite{Gromov2003,Yomdin1987};
this value also follows from Oguiso's calculation
\cite[Theorem~1.1]{Oguiso2009}.
Thus the fitted representatives of its iterates have the same
entropy as the holomorphic ones.

\subsection{Further possible applications}

The Hilbert schemes just considered are examples of
\emph{irreducible holomorphic symplectic manifolds}: simply connected
compact K\"ahler manifolds whose holomorphic $2$-forms are spanned
by an everywhere nondegenerate form.
Positive-entropy automorphisms are also known on other manifolds
of this kind obtained from K3 surfaces \cite{Ouchi2016}.
To apply Theorem~\ref{thm:finite-phase-powers} to them, one would
need to determine the phases of the eigenvalues of largest modulus
on total homology.

Another family is provided by Beauville's \emph{generalized Kummer
varieties}.  If $A$ is an abelian surface, meaning a projective
complex torus of complex dimension $2$, define, for $n\ge1$,
\[
 K_n(A):=\{Z\in A^{[n+1]}:\textstyle\sum Z=0\text{ in }A\}.
\]
Here the sum includes the multiplicity of each point of $Z$.
These are simply connected manifolds of complex dimension $2n$
\cite[Proposition~8, p.~769]{Beauville1983}.
An automorphism of $A$ fixing $0$ induces one on $K_n(A)$.
For an induced map with positive homological entropy and $n\ge2$,
applying our theorem reduces to computing its peripheral homology
eigenvalues on this fiber.


\begin{thebibliography}{99}




\bibitem{Aoun2021}
R.~Aoun,
\emph{The central limit theorem for eigenvalues},
Proc. Amer. Math. Soc. \textbf{149} (2021), no.~2, 859--873.
\url{https://doi.org/10.1090/proc/15226}.

\bibitem{Beauville1983}
A.~Beauville,
\emph{Vari\'et\'es k\"ahleriennes dont la premi\`ere classe de Chern
est nulle},
J. Differential Geom. \textbf{18} (1983), 755--782.

\bibitem{Beauville1986}
A.~Beauville,
\emph{Le groupe de monodromie des familles universelles
d'hypersurfaces et d'intersections compl\`etes},
in \emph{Complex Analysis and Algebraic Geometry
(G\"ottingen, 1985)},
Lecture Notes in Math., vol.~1194,
Springer, Berlin, 1986, 8--18.

\bibitem{BowenFranks1977}
R.~Bowen and J.~Franks,
\emph{Homology for zero-dimensional nonwandering sets},
Ann. of Math. (2) \textbf{106} (1977), no.~1, 73--92.

\bibitem{CarlsonToledo1999}
J.~A. Carlson and D.~Toledo,
\emph{Discriminant complements and kernels of monodromy
representations},
Duke Math. J. \textbf{97} (1999), no.~3, 621--648.

\bibitem{Crowley2011}
D.~Crowley,
\emph{On the mapping class groups of $\#_r(S^p\times S^p)$
for $p=3,7$},
arXiv:0905.0423, revised 2011.

\bibitem{FarbLooijenga2025}
B.~Farb and E.~Looijenga,
\emph{Entropy-minimizing diffeomorphisms of pseudo-Anosov type on K3 surfaces},
arXiv:2507.13139 (2025), to appear in Comment. Math. Helv.

\bibitem{FathiShub1979}
A.~Fathi and M.~Shub,
\emph{Some dynamics of pseudo-Anosov diffeomorphisms},
in \emph{Travaux de Thurston sur les surfaces--S\'eminaire Orsay},
Ast\'erisque, no.~66--67,
Soci\'et\'e Math\'ematique de France, 1979, pp.~181--207.

\bibitem{FelshtynLee2015}
A.~Fel'shtyn and J.~B.~Lee,
\emph{The Nielsen and Reidemeister numbers of maps on
infra-solvmanifolds of type $(R)$},
Topology Appl. \textbf{181} (2015), 62--103.

\bibitem{Franks1982}
J.~M. Franks,
\emph{Homology and Dynamical Systems},
CBMS Regional Conference Series in Mathematics, vol.~49,
American Mathematical Society, Providence, RI, 1982.

\bibitem{Fried1982}
D.~Fried,
\emph{Isentropic fitting of Anosov automorphisms},
Ergodic Theory Dynam. Systems \textbf{2} (1982), 173--183.


\bibitem{Fried1986}
D.~Fried,
\emph{Word maps, isotopy and entropy},
Trans. Amer. Math. Soc. \textbf{296} (1986), 851--859.



\bibitem{GerberKatok1982}
M.~Gerber and A.~Katok,
\emph{Smooth models of Thurston's pseudo-Anosov maps},
Ann. Sci. \'Ec. Norm. Sup\'er. (4) \textbf{15} (1982),
no.~1, 173--204.


\bibitem{Gromov2003}
M.~Gromov,
\emph{On the entropy of holomorphic maps},
Enseign. Math. (2) \textbf{49} (2003), no.~3--4, 217--235.

\bibitem{GuivarchRaugi1985}
Y.~Guivarc'h and A.~Raugi,
\emph{Fronti\`ere de Furstenberg, propri\'et\'es de contraction et
th\'eor\`emes de convergence},
Z. Wahrsch. Verw. Gebiete \textbf{69} (1985), no.~2, 187--242.

\bibitem{Joyce1996II}
D.~D.~Joyce,
\emph{Compact Riemannian $7$-manifolds with holonomy $G_2$. II},
J. Differential Geom. \textbf{43} (1996), no.~2, 329--375.

\bibitem{Krannich2020}
M.~Krannich,
\emph{Mapping class groups of highly connected $(4k+2)$-manifolds},
Selecta Math. (N.S.) \textbf{26} (2020), article 81.

\bibitem{KreckSu2025}
M.~Kreck and Y.~Su,
\emph{Mapping class group of manifolds which look like $3$-dimensional
complete intersections},
Duke Math. J. \textbf{174} (2025), 501--574.

\bibitem{Manning1971}
A.~Manning,
\emph{Axiom A diffeomorphisms have rational zeta functions},
Bull. London Math. Soc. \textbf{3} (1971), 215--220.
\bibitem{MarzantowiczPrzytyckiNil}
W.~Marzantowicz and F.~Przytycki,
\emph{Entropy conjecture for continuous maps of nilmanifolds},
Israel J. Math. \textbf{165} (2008), 349--379.

\bibitem{MarzantowiczPrzytyckiInfraNil}
W.~Marzantowicz and F.~Przytycki,
\emph{Estimates of the topological entropy from below for continuous
self-maps on some compact manifolds},
Discrete Contin. Dyn. Syst. \textbf{21} (2008),
no.~2, 501--512.
\bibitem{MatsumuraMonsky1963}
H.~Matsumura and P.~Monsky,
\emph{On the automorphisms of hypersurfaces},
J. Math. Kyoto Univ. \textbf{3} (1963/64), 347--361.

\bibitem{McMullen2016}
C.~T. McMullen,
\emph{Automorphisms of projective K3 surfaces with minimum entropy},
Invent. Math. \textbf{203} (2016), no.~1, 179--215.


\bibitem{Nakajima1997}
H.~Nakajima,
\emph{Heisenberg algebra and Hilbert schemes of points on projective surfaces},
Ann. of Math. (2) \textbf{145} (1997), 379--388.

\bibitem{Oguiso2009}
K.~Oguiso,
\emph{A remark on dynamical degrees of automorphisms of hyperk\"ahler
manifolds},
Manuscripta Math. \textbf{130} (2009), 101--111.

\bibitem{Ouchi2016}
G.~Ouchi,
\emph{Automorphisms of positive entropy on some hyperk\"ahler manifolds via
derived automorphisms of K3 surfaces},
arXiv:1608.05627.

\bibitem{Shub}
M.~Shub,
\emph{Dynamical systems, filtrations and entropy},
Bull. Amer. Math. Soc. \textbf{80} (1974), 27--41.


\bibitem{ShubSullivan1975}
M.~Shub and D.~Sullivan,
\emph{Homology theory and dynamical systems},
Topology \textbf{14} (1975), 109--132.

\bibitem{Smale}
S.~Smale,
\emph{Stability and isotopy in discrete dynamical systems},
in \emph{Dynamical Systems: Proceedings of a Symposium Held at the
University of Bahia, Salvador, 1971},
Academic Press, New York--London, 1973, pp.~527--530.

\bibitem{Thakar2026}
O.~Thakar,
\emph{Entropy-minimizing diffeomorphisms on a $G_2$-manifold},
arXiv:2602.07204, 2026.

\bibitem{WangWilkinsonKummer}
Z.~W.~Wang and A.~Wilkinson,
\emph{Entropy realization, reduction, and nonattainment in Kummer mapping classes},
manuscript in preparation.

\bibitem{WangWilkinsonRational}
Z.~W.~Wang and A.~Wilkinson,
\emph{Entropy-minimizing Smale diffeomorphisms on rational surfaces},
manuscript in preparation.

\bibitem{Yomdin1987}
Y.~Yomdin,
\emph{Volume growth and entropy},
Israel J. Math. \textbf{57} (1987), 285--300.

\end{thebibliography}
\end{document}